\documentclass[12pt,a4paper]{amsart}

\usepackage[T1]{fontenc}
\usepackage[utf8]{inputenc}
\usepackage{lmodern}
\usepackage{amsmath,amssymb,amsthm,mathtools}
\usepackage[margin=2.6cm]{geometry}
\usepackage{microtype}
\usepackage{url}
\usepackage[colorlinks=true,citecolor=blue,linkcolor=blue,urlcolor=blue]{hyperref}
\usepackage{comment}

\numberwithin{equation}{section}

\theoremstyle{plain}
\newtheorem{Th}{Theorem}[section]
\newtheorem{Lemma}[Th]{Lemma}
\newtheorem{Prop}[Th]{Proposition}
\newtheorem{Cor}[Th]{Corollary}

\theoremstyle{definition}
\newtheorem{Def}[Th]{Definition}
\newtheorem{Rem}[Th]{Remark}

\newcommand{\R}{\mathbb{R}}
\newcommand{\N}{\mathbb{N}}
\newcommand{\Pp}{\mathbb{P}}
\newcommand{\E}{\mathbb{E}}
\newcommand{\cP}{\mathcal{P}}

\newcommand{\TV}{\mathrm{TV}}
\newcommand{\RC}{\mathrm{RC}}
\newcommand{\f}{\mathrm{f}}
\newcommand{\cS}{\mathcal{S}}
\newcommand{\w}{\mathrm{w}}
\newcommand{\dist}{\operatorname{dist}}

\newcommand{\exc}{\operatorname{exc}}
\newcommand{\wt}{\operatorname{wt}}

\newcommand{\appn}{\approxeq_{N_n}}

\def\final{0}  \def\iflong{\iffalse}
\ifnum\final=0

\fi

\begin{document}

\title{Local weak limits of the random-cluster model}
\author[F. Bencs]{Ferenc Bencs}
\address{Centrum Wiskunde \& Informatica,  P.O. Box 94079 1090 GB Amsterdam, The Netherlands}
\email{ferenc.bencs@gmail.com}
\author[M. Borb\'enyi]{M\'arton Borb\'enyi}
\address{E\"otv\"os Lor\'and University, H-1117 Budapest, P\'azm\'any P\'eter s\'et\'any 1/C, and Alfr\'ed R\'enyi Institute of Mathematics, H-1053 Budapest, Re\'altanoda utca 13--15}
\email{borbenyi.marton@renyi.hu}

\keywords{random cluster model, Tutte polynomial, Bethe approximation, local convergence, Ising model, Potts model, large deviation}

\begin{abstract}
Let $d\geq 3$, $q>2$, and $w>0$.  We determine the typical
local statistics of the random-cluster model with parameters $(q,w)$ along
essentially large-girth sequences of $d$-regular graphs.  The proof compares a
colored random-cluster model with a percolated ferromagnetic two-spin model.
Their component weights agree on trees and differ by a uniformly bounded
factor on each cyclic component.  Consequently, on an essentially
large-girth sequence they have the same exponentially typical events.

Below the transition the limit is the free random-cluster measure
on the $d$-regular tree, above the transition it is the wired measure, and at
the transition the local statistics are close to the convex
hull of these two measures with exponentially high probability. If the finite graphs are uniform edge expanders, then at the transition the same conclusion holds with the two-point set
of free and wired measures. A window argument turns concentration of
Ising magnetization or edge correlations into exponential concentration
of the empirical local statistics.

On uniform edge expanders, we also prove that the wired phase has a unique giant component whose size is exponentially concentrated about its predicted value, while the free phase has no component containing a positive proportion of the vertices.
\end{abstract}

\maketitle

\section{Introduction and main result}

For a finite graph $G=(V,E)$ and parameters $q>0$, $w>0$, the \emph{random-cluster model} is the probability measure on $2^E$ given by
\begin{equation}\label{eq:rc-definition}
 \phi_{G,q,w}(A)=\frac{q^{k(V,A)}w^{|A|}}{Z_G^{\RC}(q,w)},
 \qquad
 Z_G^{\RC}(q,w)=\sum_{B\subseteq E}q^{k(V,B)}w^{|B|},
\end{equation}
where $k(V,A)$ is the number of connected components of $(V,A)$.
The edges in $A$ are called open, and their connected components are called clusters. The usual edge parameter is $p=w/(1+w)$.

Introduced by Fortuin and Kasteleyn \cite{fortuin1972random}, the model provides a common description of independent bond percolation ($q=1$), the ferromagnetic Ising model ($q=2$), and the $q$-state Potts model for integer $q\geq2$. The connection to the spin models is given by the Edwards--Sokal coupling \cite{edwards1988generalization}, while the random-cluster measure itself is defined for every real $q>0$; see \cite{grimmett2004random} for a general account.

We investigate the question: \emph{what does a typical random-cluster sample look like locally on a large locally tree-like regular graph?}
We answer it by giving exponential concentration of its empirical local statistics, including at the first-order transition. In this paper we assume that the finite graphs in question are $d$-regular, however the proofs and method does not need this assumption. It is enough they have uniformly bounded degrees and the limit is the $d$-regular tree.

\subsection*{Local statistics and main result}

Throughout, $T_d$ is the infinite $d$-regular tree rooted at $o$, with $d\geq3$. Let $L(G,g)$ be the number of cycles of $G$ of length less than $g$. A sequence $(G_n)$ of $d$-regular graphs is \emph{essentially large-girth} if $|V(G_n)|\to\infty$ and
\begin{equation}\label{eq:elg}
     \frac{L(G_n,g)}{|V(G_n)|}\longrightarrow0
     \qquad\text{for every fixed }g\geq3.
\end{equation}
For $d$-regular graph sequences, this is equivalent to Benjamini--Schramm convergence to $T_d$: the neighborhood of a uniformly chosen vertex is a tree with probability tending to one at every fixed radius \cite{benjamini2001recurrence}.

For a vertex- and/or edge-labeling $\xi$ of a finite graph $G$, let
\begin{equation}\label{eq:local-statistic}
     S_r(\xi)=\frac1{|V(G)|}\sum_{v\in V(G)}
     \delta_{(B_G(v,r),v,\xi|_{B_G(v,r)})},
\end{equation}
where neighborhoods are identified up to rooted labeled isomorphism.
We call these empirical local statistics the \emph{local landscape}.
For fixed degree, radius, and finite label alphabets, their state space is finite. 
Write $d_{\TV}$ for total variation and $\dist_{\TV}(\rho,K)=\inf_{\kappa\in K}d_{\TV}(\rho,\kappa)$.

For $q\geq1$, let $\nu^{\f}_{q,w}$ and $\nu^{\w}_{q,w}$ be the free and wired random-cluster measures on $T_d$, obtained as weak limits on finite balls, respectively without boundary identifications and with all boundary vertices identified \cite{grimmett2004random,haggstrom1996random}. Since these balls are trees, $\nu^{\f}_{q,w}$ is independent bond percolation with edge-opening probability $w/(q+w)$. By boundary-condition monotonicity, every weak limit $\nu$ obtained on growing balls with arbitrary boundary conditions satisfies \cite{grimmett2004random}

\[
    \nu^{\f}_{q,w}\preccurlyeq \nu \preccurlyeq \nu^{\w}_{q,w}.
\]
For $q>2$, the order--disorder transition on essentially large-girth
$d$-regular graphs occurs at \cite{bencs2023random}
\begin{equation}\label{eq:critical-w}
    w_c(d,q)=\frac{q-2}{(q-1)^{1-2/d}-1}-1.
\end{equation}

In our theorem, we will identify the local landscape, showing that depending on the relation of $w$ to $w_c(d,q)$ it will be close to either  $\nu^{\f}_{q,w}$ or $\nu^{\w}_{q,w}$. At criticality, expansion gives a stronger conclusion.

We say $G$ is an $\alpha$-\emph{edge expander} if
\begin{equation}\label{eq:edge-expansion}
     |\partial_E U|\geq\alpha|U|
     \qquad\text{whenever }U\subseteq V(G),\quad |U|\leq|V(G)|/2,
\end{equation}
where $\partial_E U$ is the set of edges with exactly one endpoint in $U$.

\begin{Th}\label{thm:main}
Let $d\geq3$, let $(G_n)$ be an essentially large-girth sequence of
$d$-regular graphs, and let $A_n\sim\phi_{G_n,q,w}$, where $q>2$ and
$w>0$. For every $r\in\N$ and $\varepsilon>0$ there are constants
$c,C>0$ such that the following assertions hold for all sufficiently large
$n$.
\begin{enumerate}
 \item If $0<w<w_c(d,q)$, then
 \[
  \Pp\!\left(d_{\TV}\bigl(S_r(A_n),
  \nu^{\f}_{q,w}|_{B(o,r)}\bigr)>\varepsilon\right)
  \leq Ce^{-c|V(G_n)|}.
 \]
 \item If $w>w_c(d,q)$, then the same estimate holds with
 $\nu^{\w}_{q,w}$ in place of $\nu^{\f}_{q,w}$.
 \item If $w=w_c(d,q)$, then
 \[
  \Pp\!\left(\dist_{\TV}\!\left(S_r(A_n),
  \operatorname{conv}\{\nu^{\f}_{q,w}|_{B(o,r)},
  \nu^{\w}_{q,w}|_{B(o,r)}\}\right)>\varepsilon\right)
  \leq Ce^{-c|V(G_n)|}.
 \]
 If, in addition, every $G_n$ is an $\alpha$-edge expander for some
 $\alpha>0$, then
 \[
  \Pp\!\left(\dist_{\TV}\!\left(S_r(A_n),
  \{\nu^{\f}_{q,w}|_{B(o,r)},
  \nu^{\w}_{q,w}|_{B(o,r)}\}\right)>\varepsilon\right)
  \leq Ce^{-c|V(G_n)|}.
 \]
\end{enumerate}
\end{Th}

The theorem concerns every real $q>2$ and every $d\geq3$. Away from the transition, no expansion assumption is needed. At the transition, expansion replaces the segment joining the two tree laws by its two endpoints.
Uniformly random $d$-regular graphs, indexed by their admissible number of vertices, form an essentially large-girth sequence almost surely \cite{mckay2004short,bencs2023random}.
Thus the previous statement holds with probability 1 for any realization of a sequence of random $d$-regular graphs.

\subsection*{Local landscapes and local weak convergence}

The statistic $S_r(A_n)$ is the conditional law of the labeled neighborhood of a uniformly chosen root, given the entire configuration $A_n$.
Averaging over $A_n$ gives $\E S_r(A_n)$, whose convergence is local weak convergence in average; see \cite[Definition~2.3(A)]{montanari2012weak}.
Theorem~\ref{thm:main} instead controls the local statistics of a single sample, with an exponentially small failure probability.
Away from $w_c(d,q)$, it therefore implies convergence of $\E S_r(A_n)$ in total variation to the corresponding free or wired tree marginal. Convergence of these expectations alone does not, in general, imply concentration of $S_r(A_n)$.

At criticality, without expansion, the theorem allows the empirical law of one sample to be close to a nontrivial convex combination of the two tree marginals. On expanders, a sample is instead close to one endpoint with exponentially high probability. 
Averaging over samples can still produce a nontrivial mixture. The theorem does not determine its weight, or assert that this weight converges.

A related question asks whether the finite-volume marginal at most vertices is close to a fixed tree marginal, rather than only whether its average over vertices is close; see \cite[Definition~1.11]{basak2025potts}.
In Section~\ref{sec:probability}, we combine Theorem~\ref{thm:main} with random-cluster monotonicity to obtain this conclusion away from the transition: the radius-$r$ marginal is close to the corresponding free or wired tree marginal at all but a vanishing proportion of vertices (Theorem~\ref{thm:conv-in-probability}).

\subsection*{The giant component}

The main theorem, together with a sprinkling argument using expansion, also determines the presence and size of a giant component. 
The following consequence is proved in a more precise form in Proposition~\ref{thm:unique-giant}.

\begin{Th}[Component sizes on expanders]\label{cor:giant-intro}
Under the assumptions of Theorem~\ref{thm:main}, suppose that every $G_n$ is an $\alpha$-edge expander for some $\alpha>0$. Let $a_n,b_n$ be the numbers of vertices in the largest and second largest open components, with $b_n=0$ if there is only one component, and put
\[
 \theta(w)=\nu^{\w}_{q,w}(o\leftrightarrow\infty).
\]
For every $\varepsilon>0$ there are $c,C>0$ such that, for all sufficiently large $n$,
\[
 \Pp\bigl(b_n\geq\varepsilon|V(G_n)|\bigr)
 \leq Ce^{-c|V(G_n)|}.
\]
For the largest component, the following conclusions hold.
\begin{enumerate}
 \item If $w<w_c(d,q)$, then
 \[
  \Pp\bigl(a_n\geq\varepsilon|V(G_n)|\bigr)
  \leq Ce^{-c|V(G_n)|}.
 \]
 \item If $w>w_c(d,q)$, then $\theta(w)>0$ and
 \[
  \Pp\!\left(\left|\frac{a_n}{|V(G_n)|}-\theta(w)\right|
             >\varepsilon\right)
  \leq Ce^{-c|V(G_n)|}.
 \]
 \item If $w=w_c(d,q)$, then $\theta(w)>0$ and
 \[
  \Pp\!\left(\min\left\{\frac{a_n}{|V(G_n)|},
            \left|\frac{a_n}{|V(G_n)|}-\theta(w)\right|\right\}
            >\varepsilon\right)
  \leq Ce^{-c|V(G_n)|}.
 \]
\end{enumerate}
\end{Th}

At criticality, part~(3) states that either there is no giant, or there is a giant whose size is approximately $\theta(w)N_n$. The first and second cases correspond to the free and wired landscapes, respectively.

The proof uses the continuity under independent thinning established in Lemma~\ref{lem:glue_large_comp} and an expander sprinkling argument from \cite{krivelevich2020asymptotics}.

\subsection*{The phase diagram}

For $q>2$, let $w_u(d,q)$ denote the threshold below which the free and wired tree measures coincide and above which they differ.
It is also the wired percolation threshold, where the percolation probability has a discontinuity \cite{haggstrom1996random}.
The free measure percolates precisely when $w>q/(d-2)$. These thresholds satisfy \cite{haggstrom1996random,bencs2023random}
\begin{equation}\label{eq:threshold-order}
    w_u(d,q)<w_c(d,q)<\frac{q}{d-2}.
\end{equation}
Thus, for $w_u(d,q)<w<w_c(d,q)$, the wired tree measure already percolates, but Theorem~\ref{thm:main} still selects the free landscape. At $w=w_c(d,q)$, the free measure does not percolate, whereas the wired measure does (Lemma~\ref{lem:glue_large_comp}). 
This difference is reflected in the two component-size alternatives of Theorem~\ref{cor:giant-intro}.

A separate uniqueness question concerns Gibbs measures whose conditional distributions wire together all infinite components of the exterior configuration. Blanca, Gheissari, Park, and Zhang \cite[Theorem~1.1]{blanca2026uniqueness} prove that for $w>q/(d-2)$ the only such measure is $\nu^{\w}_{q,w}$, resolving a conjecture of H\"aggstr\"om \cite{haggstrom1996random}.

\subsection*{Related work}

For the Ising model, Dembo and Montanari \cite{dembo2010ising} determined the limiting free energy and studied local marginals on locally tree-like graphs. Montanari, Mossel, and Sly \cite{montanari2012weak} identified the zero-field local limit and proved a conditional pure-phase result on expanders. Dembo, Montanari, and Sun \cite{dembo2013factor} developed free-energy results for more general spin systems, and Dembo, Montanari, Sly, and Sun \cite{dembo2014replica} determined the limiting Potts free energy in all temperature regimes for even $d$.

For integer $q$, Galanis, \v{S}tefankovi\v{c}, Vigoda, and Yang \cite{galanis2016ferromagnetic} identified the order--disorder transition on random regular graphs. Helmuth, Jenssen, and Perkins  \cite{helmuth2020finite} studied phase coexistence, finite-size scaling, and algorithms for sufficiently large $q$ under additional expansion assumptions. Bencs, Borb\'enyi, and Csikv\'ari \cite{bencs2023random} determined the limiting random-cluster free energy for every real $q\geq2$ on essentially large-girth $d$-regular graph sequences, including the phase-transition \eqref{eq:critical-w}.
Can and van der Hofstad \cite{can2025random} extended the two-spin comparison to external fields and established corresponding free-energy and phase-diagram results on regular graphs.

Basak, Dembo, and Sly \cite{basak2025potts} proved free/wired local-limit results away from criticality for integer $q$, as well as critical mixture results for even $d$ with a positive external field. 
Their zero-field results also describe the Potts measure on expanders after conditioning on its dominant color.
Du and Zhou \cite{du2025critical} obtained critical local-limit
results on locally regular-tree-like expanders for both Potts measures
with integer $q\geq3$ and random-cluster measures with real $q>2$,
in both cases assuming a strictly positive external field.
In the same positive external field regime, they constructed graph
sequences with prescribed critical Potts mixture weights.
Their stated results do not cover the zero-field regime considered here.

Recently, Blanca, Gheissari, Park, and Zhang \cite[Theorem~1.3]{blanca2026uniqueness} proved rapid convergence of the random-cluster sampling dynamics on random regular graphs for $w>q/(d-2)$ when $q\geq C\log d$, with $C$ sufficiently large.
Li \cite{li2026nearlinear} removed this restriction on $q$, obtaining a $|V(G)|^{1+o(1)}$ bound throughout that range for every real $q>2$. Galanis and \v{S}tefankovi\v{c} \cite[Theorem~2]{galanis2026equilibrium} proved $|V(G)|^{3/2+o(1)}$ convergence within the ordered phase from all-open initial conditions for $w\geq w_c(d,q)$, and within the disordered phase from all-closed initial conditions for $w\leq w_c(d,q)$, for every real $q>2$.

These results concern the convergence of sampling algorithms on random regular graphs. Our theorem instead describes the local statistics of a configuration sampled from the random-cluster measure on a given essentially large-girth graph sequence.

\subsection*{Proof strategy}

The proof develops the two-spin comparison in \cite{bencs2023random,can2025random}. We compare a colored random-cluster model with a percolated ferromagnetic two-spin model. 
Their component weights agree on trees and differ by a uniformly bounded factor on each cyclic component, independently of its excess.
Essential large girth implies that the number of cyclic components is $o(|V(G_n)|)$ uniformly in the edge configuration. 
The Radon--Nikodym derivatives between the two colored laws are therefore bounded above and below by subexponential factors, so exponentially unlikely events transfer between the two models.

On $d$-regular graphs, the auxiliary two-spin model is equivalent to a ferromagnetic Ising model with an external field that is negative below $w_c(d,q)$, positive above it, and zero at the transition. In the relevant regimes, the percolated minus and plus tree measures, after forgetting the spins, give the free and wired random-cluster measures, respectively.

To establish exponential concentration of the local landscape, we introduce a new window argument. It allows us to pass from concentration of magnetization or edge correlations to exponential concentration of empirical local statistics. On expanders, an additional argument rules out macroscopic coexistence of the two phases.

\subsection*{Structure of the paper}

Sections~\ref{sec:independent-ldup} and \ref{sec:windows} establish the concentration and window lemmas. Sections~\ref{sec:ising-field}--\ref{sec:percolated-ising} prove the Ising and percolated Ising landscape results. 
Section~\ref{sec:rc-transfer} transfers them to the random-cluster model and identifies the tree measures. Section~\ref{sec:probability} proves convergence of finite-volume marginals around all but a vanishing proportion of vertices. Section~\ref{sec:giant} proves the component-size results, including the phase-dependent statement at criticality.

\noindent\emph{Notation.}
Here and below, $N_n=|V(G_n)|$, and on finite spaces we use 
$d_{\TV}(\mu,\nu)=\frac12\sum_x|\mu(x)-\nu(x)|$.
We write $a_n\appn b_n$ if there are constants $c,C>0$ such that 
$|a_n-b_n|\leq Ce^{-cN_n}$ for all sufficiently large $n$.
These constants may depend on fixed model parameters, radii and error tolerances. For conditional estimates, $\appn$ is understood uniformly over the stated conditioning data. In particular, $\Pp(E_n)\appn0$ is equivalent to $\Pp(E_n^c)\appn1$.

\subsection*{AI disclosure}

The results of this manuscript were announced
on multiple occasions, first in January 2025. AI tools were used to revise
and edit parts of the manuscript, simplify and streamline the argument. It was also used for finding existing results in the literature. The authors are responsible for the
final text and mathematical arguments.

\subsection*{Acknowledgments}

The authors thank Péter Csikvári for many discussions on the topic. They also thank Tyler Helmuth and Will Perkins for useful discussions and Gábor Pete for discussions about phase transitions. The second author thanks Balázs Ráth and Bálint Tóth for discussions on large deviations, and the first author thanks Serte Donderwinkel for discussions on local convergence.

\thanks{The first author is supported by the Netherlands Organisation of Scientific Research (NWO): VI.Veni.222.303. The second author is supported by Dynasnet European Research Council Synergy project -- grant number ERC-2018-SYG 810115 and the EKÖP-25 University Research Scholarship Program of the Ministry for Culture and Innovation from the Source of the National Research, Development and Innovation Fund.}

\section{Large-deviation bounds for independent variables}
\label{sec:independent-ldup}

We first record a concentration bound for the empirical law of independent variables, which need not have the same distribution. 
In Section~\ref{sec:windows}, we will apply it after conditioning on the spins outside separated neighborhoods. The convex-set version below will allow these neighborhoods to have different conditional laws.

\begin{Prop}[Empirical-measure Hoeffding bound]\label{prop:hoeffding}
Let $\Omega$ be a finite set and let $X_1,\dots,X_m$ be independent,
not necessarily identically distributed, $\Omega$-valued random variables.
Put
\[
 \widehat\mu_m=\frac1m\sum_{i=1}^m\delta_{X_i},
 \qquad
 \overline\mu_m=\frac1m\sum_{i=1}^m\mathcal L(X_i)=\E \widehat\mu_m,
\] where $\mathcal L(X)$ denotes the distribution of $X$.
Then, for every $\varepsilon>0$,
\begin{equation}\label{eq:empirical-hoeffding}
 \Pp\bigl(d_{\TV}(\widehat\mu_m,\overline\mu_m)
 \geq\varepsilon\bigr)
 \leq 2|\Omega|\exp\!\left(-\frac{8\varepsilon^2m}{|\Omega|^2}\right).
\end{equation}
\end{Prop}

\begin{proof}
Write $k=|\Omega|$.  For each $a\in\Omega$ define
\[
 Y_i^a=\mathbf 1_{\{X_i=a\}}.
\]
Then the variables $Y_1^a,\ldots,Y_m^a$ are independent and take values in
$[0,1]$, while
\[
 \widehat\mu_m(a)-\overline\mu_m(a)
 =\frac1m\sum_{i=1}^m\bigl(Y_i^a-\E Y_i^a\bigr).
\]
Hoeffding's inequality therefore gives
\begin{equation}\label{eq:coordinate-hoeffding}
 \Pp\bigl(|\widehat\mu_m(a)-\overline\mu_m(a)|\geq t\bigr)
 \leq 2e^{-2mt^2}.
\end{equation}
On the other hand,
\[
 2d_{\TV}(\widehat\mu_m,\overline\mu_m)
 =\sum_{a\in\Omega}
   |\widehat\mu_m(a)-\overline\mu_m(a)|.
\]
Thus, if the total-variation distance is at least $\varepsilon$, at least one
coordinate has absolute difference at least $2\varepsilon/k$.  Taking
$t=2\varepsilon/k$ in \eqref{eq:coordinate-hoeffding} and summing over the
$k$ possible coordinates proves
\[
 \Pp\bigl(d_{\TV}(\widehat\mu_m,\overline\mu_m)\geq\varepsilon\bigr)
 \leq 2k\exp\!\left(-\frac{8\varepsilon^2m}{k^2}\right).
\]
\end{proof}

\begin{Cor}\label{cor:convex-hoeffding}
Let $K\subseteq\cP(\Omega)$ be convex.  If the law of each $X_i$ in
Proposition~\ref{prop:hoeffding} belongs to the closed
$\eta$-neighborhood of $K$, then
\[
 \Pp\bigl(\dist_{\TV}(\widehat\mu_m,K)\geq\eta+\varepsilon\bigr)
 \leq 2|\Omega|\exp\!\left(-\frac{8\varepsilon^2m}{|\Omega|^2}\right).
\]
\end{Cor}

\begin{proof}
Fix $\zeta>0$.  For each $i$, choose $\kappa_i\in K$ such that
\[
 d_{\TV}(\mathcal L(X_i),\kappa_i)\leq\eta+\zeta.
\]
Since $K$ is convex, $\overline\kappa=m^{-1}\sum_i\kappa_i$ belongs to
$K$.  Convexity of total variation in both arguments gives
\[
 d_{\TV}(\overline\mu_m,\overline\kappa)
 \leq\frac1m\sum_{i=1}^m
 d_{\TV}(\mathcal L(X_i),\kappa_i)
 \leq\eta+\zeta.
\]
Letting $\zeta\downarrow0$ yields
$\dist_{\TV}(\overline\mu_m,K)\leq\eta$.  Consequently, by the triangle
inequality,
\[
 \{\dist_{\TV}(\widehat\mu_m,K)\geq\eta+\varepsilon\}
 \subseteq
 \{d_{\TV}(\widehat\mu_m,\overline\mu_m)\geq\varepsilon\}.
\]
Proposition~\ref{prop:hoeffding} now gives the claimed estimate.
\end{proof}

\section{Local statistics and windows}\label{sec:windows}
Neighborhoods in the full graph overlap, so the independent-variable bounds of Section~\ref{sec:independent-ldup} do not apply directly.
We will construct windows of well-separated vertices whose local statistics approximate those of the whole graph. 
We then use these windows to turn concentration of a local observable into concentration of the full local landscape in Theorem~\ref{thm:landscape}.

Let $(G_n)$ have maximum degree at most $d$ and $|V(G_n)|\to\infty$, and let $\mu_n$ be a law on
labelings of $G_n$ by fixed finite alphabets.  For nonempty $W\subseteq V(G_n)$, let
\[
 S_r(W,\xi)=\frac1{|W|}\sum_{v\in W}
 \delta_{(B_{G_n}(v,r),v,\xi|_{B_{G_n}(v,r)})}.
\]

\begin{Def}
A sequence $W_n\subseteq V(G_n)$ is an
$(R,r,\varepsilon)$-\emph{window} for $(\mu_n)$ if there is a constant
$\alpha>0$ such that
\begin{enumerate}
 \item $d_{G_n}(u,v)>2R$ for distinct $u,v\in W_n$;
 \item $|W_n|\geq\alpha|V(G_n)|$;
 \item for $\xi_n\sim\mu_n$,
 \[
  \Pp\bigl(d_{\TV}(S_r(\xi_n),S_r(W_n,\xi_n))
  >\varepsilon\bigr)\appn0.
 \]
\end{enumerate}
\end{Def}

\begin{Th}[Existence of windows]\label{thm:windows}
Fix $R,r\in\N$ and $\varepsilon>0$.  Windows exist for every sequence of
probability laws on bounded-degree, finitely labeled graphs.  Moreover:
\begin{enumerate}
 \item one window can be chosen simultaneously for any fixed finite family
 of such laws and any fixed finite list of radii and tolerances;
 \item if $V_n^{\circ}\subseteq V(G_n)$ and
 $|V_n^{\circ}|=(1-o(1))|V(G_n)|$, then the windows may be required to lie
 in $V_n^{\circ}$.
\end{enumerate}
For $d$-regular graphs, the analogous statement holds for edge-rooted local statistics.
\end{Th}

\begin{proof}
Write $N_n=|V(G_n)|$ and first take $V_n^{\circ}=V(G_n)$.  We construct the
window by random sampling and then fix one successful realization.

\emph{Step 1: approximate the global statistic by a random sample.}
Choose
$m=\lfloor\lambda N_n\rfloor$ vertices $U_1,\ldots,U_m$ independently and
uniformly, with replacement, and let $U$ denote the resulting multiset.  For
every fixed labeling $\xi$, the rooted $r$-neighborhood types at the sampled
vertices are i.i.d. with common law $S_r(\xi)$.  The number of possible types
is bounded in terms of $d,r$ and the label alphabets, but not in terms of $n$
or $\xi$.  Proposition~\ref{prop:hoeffding} therefore gives
\begin{equation}\label{eq:random-window-sampling}
 \Pp_U\bigl(d_{\TV}(S_r(U,\xi),S_r(\xi))>\varepsilon/3\bigr)
 \leq C_0e^{-c_0m}\appn0,
\end{equation}
where $C_0,c_0$ depend only on $d,r,\varepsilon$ and the alphabets.

For a labeling law $\mu_n$, let
\[
 F_n(U)=\mu_n\bigl(
 d_{\TV}(S_r(U,\xi),S_r(\xi))>\varepsilon/3\bigr).
\]
Fubini's theorem and \eqref{eq:random-window-sampling} imply
$\E_UF_n(U)\leq C_0e^{-c_0m}\appn0$.  Hence Markov's inequality gives
\[
 \Pp_U\bigl(F_n(U)>C_0e^{-c_0m/2}\bigr)
 \leq e^{-c_0m/2}\appn0.
\]
Taking a union bound over the fixed finite family of laws, radii and
tolerances shows that, with probability $\appn1$, the same sample $U$
has the required exponentially small conditional failure probability for all
of them.

\emph{Step 2: prune the sample to obtain separated centers.}
Let $b_{2R}$ be the largest possible size of a radius-$2R$ ball in a graph of
maximum degree $d$.  Mark an occurrence $U_i$ if another sampled occurrence
lies within graph distance $2R$ of it, and delete all marked occurrences.
The unmarked occurrences form a set $W$ whose distinct vertices have distance
greater than $2R$.  For each $i$, the probability of being marked is at most
$(m-1)b_{2R}/N_n$, so the expected deleted fraction is at most
\[
 \frac{(m-1)b_{2R}}{N_n}\leq2\lambda b_{2R}
\]
for all large $n$.  Choose $\lambda>0$ sufficiently small that Markov's
inequality gives, with probability at least $1/2$, both
\[
 \frac{|U\setminus W|}{|U|}\leq\varepsilon/3
 \qquad\text{and}\qquad |W|\geq m/2.
\]
Removing a fraction $\theta$ of the atoms from an empirical measure changes
that measure in total variation by at most $\theta$.  Consequently, on this
event, for every labeling $\xi$,
\[
 d_{\TV}(S_r(U,\xi),S_r(W,\xi))
 \leq \frac{|U\setminus W|}{|U|}\leq\varepsilon/3.
\]
The sampling property from Step~1 has probability $\appn1$, while the
pruning property has probability at least $1/2$.  Thus the two properties can
be satisfied simultaneously for all sufficiently large $n$.  Fix one such
realization.  Since $m\geq\lambda N_n/2$ for large $n$, the resulting set has
$|W|\geq\lambda N_n/4$.  The two triangle-inequality errors above, together
with a harmless rescaling of the input tolerance, give the window property.
The finitely many initial values of $n$ can be absorbed into the constants.

\emph{Step 3: restrict the allowed centers.}
If $|V_n^{\circ}|=(1-o(1))N_n$, sample from $V_n^{\circ}$.  The uniform
root law on $V_n^{\circ}$ differs in total variation by $o(1)$ from the
uniform root law on $V(G_n)$, uniformly in the labeling, so the same proof
applies after increasing $n$.  For edge-rooted statistics on $d$-regular graphs, use uniformly sampled edges in place of vertices.  Here $|E(G_n)|=dN_n/2$, so the exponential scale is still $N_n$.
The number of possible local types and
the size of a fixed-radius conflict neighborhood are again bounded solely in
terms of $d$ and the radius.  This proves the edge-rooted version as well.
\end{proof}

The last clause will always be used with the allowed centers equal to the set
of vertices or edges whose radius-$R$ neighborhood is a tree.  This
set has density $1-o(1)$ under \eqref{eq:elg}.

The next theorem explains how the windows will be used. If a local observable has a concentrated global average near its maximal tree value, then most window neighborhoods must also have near-maximal conditional expectations. A stability assumption identifies their conditional laws, and independence gives concentration of the local landscape. We first fix the Gibbs formalism. Let $\mathcal A$ be a finite alphabet. For $U\subseteq V(G)$, write
\[
\partial U=\{x\in V(G)\setminus U:\text{ there is }y\in U\text{ with }xy\in E(G)\}.
\]
We say that we have a Markov specification with alphabet $\mathcal A$ if, for every finite graph $G=(V,E)$, every $U\subseteq V$, and every boundary condition $\tau\in\mathcal A^{\partial U}$, we are given a probability measure
$\mu_U^\tau$
on $\mathcal A^U$, in an isomorphism-invariant way, with the usual spatial Markov property: if $U_1,\ldots,U_k$ are the connected components of $G[U]$, then under $\mu_U^\tau$ the configurations on the sets $U_i$ are independent and have the corresponding induced Gibbs measures. A probability measure $\mu_G$ on $\mathcal A^{V(G)}$ is a Gibbs distribution for this specification if, for every $U\subseteq V(G)$, conditionally on the configuration outside $U$, the law inside $U$ is $\mu_U^\tau$, where $\tau$ is the induced boundary condition. We also allow randomized boundary conditions, in which case $\mu_U^\tau$ denotes the corresponding mixture. For $U=B_{ T_d}(o,R)$ we abbreviate this measure by $\mu_R^\tau$; thus $\tau$ is a boundary condition on the vertices of $B_{T_d}(o,R+1)\setminus B_{ T_d}(o,R)$.

\begin{Th}\label{thm:landscape}
    Let $(G_n)$ be an essentially large-girth sequence of $d$-regular graphs. Let $\mu_n$ be a Gibbs distribution on $G_n$ for a fixed Markov specification with alphabet $\mathcal A$, and let $\xi_n\sim\mu_n$.
    
    Let $s\geq 0$, and let $F$ be a function on $\mathcal A$-labelled rooted radius-$s$ graphs, up to rooted labelled isomorphism, with values in $[-1,1]$. Put
    \[
        X_n
        =
        \frac{1}{|V(G_n)|}
        \sum_{v\in V(G_n)}
        F\bigl(B_{G_n}(v,s),v,\xi_n|_{B_{G_n}(v,s)}\bigr).
    \]
    Fix $r\geq 0$, and let $K_r$ be a non-empty compact convex subset of the probability measures on the $\mathcal A$-labelled rooted ball $B_{T_d}(o,r)$.
    
    For a spin configuration on a tree ball, write
    \[
        F_o
        =
        F\bigl(B_{T_d}(o,s),o,\xi|_{B_{T_d}(o,s)}\bigr).
    \]
    Suppose that there is a number $a_\star$ such that the following assertions hold.
    \begin{enumerate}
        \item For every $\eta>0$ there are $c,C>0$ such that
        \[
            \mathbb P\bigl(|X_n-a_\star|>\eta\bigr)
            \leq Ce^{-c|V(G_n)|}
        \]
        for all sufficiently large $n$.
    
        \item There are numbers $u_R\geq 0$, with $u_R\to 0$ as $R\to\infty$, such that, for every $R\geq s$,
        \[
            \sup_\tau \mathbb E_{\mu_R^\tau}F_o
            \leq a_\star+u_R,
        \]
        where the supremum is over all boundary conditions $\tau$.
    
        \item For every $\zeta>0$, there are $R_0\geq \max\{r,s\}$ and $\delta>0$ such that, whenever $R\geq R_0$ and $\tau$ is an arbitrary, possibly randomized, boundary condition,
        \[
            \mathbb E_{\mu_R^\tau}F_o\geq a_\star-\delta
            \quad\Longrightarrow\quad
            \dist_\TV\bigl(\mu_R^\tau|_{B(o,r)},K_r\bigr)<\zeta.
        \]
    \end{enumerate}
    
    Then, for every $\varepsilon>0$, there are $c,C>0$ such that
    \[
        \mathbb P\left[
            \dist_\TV\bigl(S_r(\xi_n),K_r\bigr)>\varepsilon
        \right]
        \leq Ce^{-c|V(G_n)|}
    \]
    for all sufficiently large $n$.
    
    The analogous statement holds for edge-rooted local statistics. 
\end{Th}

In later sections, we will use this theorem in the following two settings:

\begin{itemize}
    \item $\mu_n$ is the Ising model with $\beta,h>0$ and $K_r=\{\mu^+|_{B_{T_d}(o,r)}\}$, where $\mu^+$ is the infinite volume Gibbs measure with the $+$ boundary condition.    \item $\mu_n$ is the Ising model with $\beta>0,h=0$ and $K_r=\{\lambda\mu^+|_{B_{T_d}(o,r)}+(1-\lambda)\mu^-|_{B_{T_d}(o,r)}:\ \lambda\in[0,1]\}$.
\end{itemize}

\begin{proof}
    \textit{Step 1: choose the scales.}
    Fix $\varepsilon>0$. Apply assumption~(3) with local tolerance $\varepsilon/20$, and let $R_0$ and $\delta>0$ be the resulting constants. Choose $a>0$ so small that
    \[
        \frac{3a}{\delta+a}<\frac{\varepsilon}{20}.
    \]
    Then choose $R\geq R_0$ so large that
    \[
        u_R\leq a.
    \]
    Finally use Theorem~\ref{thm:windows} to choose one window $W_n\subseteq V(G_n)$  simultaneously for the radius-$s$ statistic with tolerance $a/8$ and the radius-$r$ statistic with tolerance $\varepsilon/8$. We choose the  separation parameter large enough that the balls
    \[
        I_v=B_{G_n}(v,R), \qquad v\in W_n,
    \]
    are pairwise disjoint, and no edge joins two distinct balls. We also require the centers to have tree radius-$(R+1)$ neighborhoods. Thus, with probability $\appn1$,
    \[
        d_{\mathrm{TV}}\bigl(S_s(W_n,\xi_n),S_s(\xi_n)\bigr)<\frac a4
    \qquad\textrm{and}\qquad
        d_{\mathrm{TV}}\bigl(S_r(W_n,\xi_n),S_r(\xi_n)\bigr)
        <\frac{\varepsilon}{4}.
    \]
    
    Put
    \[
        X_{W_n}
        =
        \frac{1}{|W_n|}
        \sum_{v\in W_n}
        F\bigl(B_{G_n}(v,s),v,\xi_n|_{B_{G_n}(v,s)}\bigr).
    \]
    Since $F$ takes values in $[-1,1]$, we have
    \[
        |X_{W_n}-X_n|
        \leq
        2d_{\mathrm{TV}}\bigl(S_s(W_n,\xi_n),S_s(\xi_n)\bigr).
    \]
    Thus, the radius-$s$ window property and assumption~(1), applied with $\eta=a/2$, give
    \begin{equation}    \label{eq:conditional-center-concentration}
        \mathbb P\bigl(|X_{W_n}-a_\star|>a\bigr)
        \appn0.
    \end{equation}

    \textit{Step 2: condition on the exterior.}
    Condition on all spins outside the union of the sets $I_v$, $v\in W_n$, and call the resulting boundary condition $\tau$. By the spatial Markov property, the spin configurations in the sets $I_v$ are conditionally independent. Put
    \[
        m_v^\tau
        =
        \mathbb E\left[
            F\bigl(B_{G_n}(v,s),v,\xi_n|_{B_{G_n}(v,s)}\bigr)
            \,\middle|\,\tau
        \right],
    \]
    and
    \[
        m_W^\tau
        =
        \frac{1}{|W_n|}
        \sum_{v\in W_n}m_v^\tau.
    \]
    Conditionally on $\tau$, the random variables appearing in the definition of $X_{W_n}$ are independent and take values in $[-1,1]$. Hoeffding's inequality therefore gives, uniformly in the boundary data,
    \begin{equation}\label{eq:window-magnetization-positive-field}
        \mathbb P\left(
            |X_{W_n}-m_W^\tau|>a
            \,\middle|\,\tau
        \right)
        \appn0.
    \end{equation}

\textit{Step 3: exponential concentration of the conditional average.}
    By the triangle inequality,
    \begin{align*}
         \Pp\bigl(|m_W^\tau-a_\star|>2a\bigr)
         &\leq \Pp\bigl(|X_{W_n}-a_\star|>a\bigr)\\
         &\quad+\Pp\bigl(|X_{W_n}-m_W^\tau|>a\bigr)\appn0.
    \end{align*}
    
    Here the second term is bounded by integrating
    \eqref{eq:window-magnetization-positive-field} over the boundary data.
    Hence, with probability $\appn1$,
    \begin{equation}\label{eq:average-prediction}
        |m_W^\tau-a_\star|\leq2a.
    \end{equation}

    \textit{Step 4: discard the few locally unstable centers.}
    Consider boundary data satisfying \eqref{eq:average-prediction}.
    By assumption~(2) and the choice of $R$, every center satisfies
    \[
        m_v^\tau\leq a_\star+a.
    \]
    Let $b$ be the proportion of centers $v\in W_n$ for which
    \[
        m_v^\tau<a_\star-\delta.
    \]
    Then
    \[
        m_W^\tau \le
        b(a_\star-\delta)+(1-b)(a_\star+a)  =  a_\star+a-b(\delta+a).
    \]
    Together with the lower bound $m_W^\tau\ge a_\star-2a$ from \eqref{eq:average-prediction} , this yields
    \begin{equation}\label{eq:bad-center-proportion-positive-field}
        b\le \frac{3a}{\delta+a}<\frac{\varepsilon}{20}.
    \end{equation}

    \textit{Step 5: exponential concentration of the neighborhoods.}
   For every remaining center, assumption~(3) says that the conditional law of the labelled radius-$r$ ball is within $\varepsilon/20$ of $K_r$. The exceptional centers in \eqref{eq:bad-center-proportion-positive-field} contribute at most their proportion to total variation. Since $K_r$ is convex, the average conditional law of the radius-$r$ neighborhoods over $W_n$ is therefore within $\varepsilon/10$ of $K_r$.

    Conditionally on $\tau$, the radius-$r$ configurations at the window centers are independent. Proposition~\ref{prop:hoeffding}, applied to their finite set of possible labelled types, therefore shows that
    \[
        \Pp\left(
            \dist_\TV\left(S_r(W_n,\xi_n),K_r\right)>\frac{\varepsilon}{2}
            \,\middle|\,\tau
        \right)
        \appn0.
    \]
    Together with the exponentially small exceptional set of boundary data from Step~3 and the fact that $|W_n|$ is a positive proportion of $|V(G_n)|$, we obtain
    \[
        \Pp\left(
            \dist_\TV\left(S_r(W_n,\xi_n),K_r\right)>\frac{\varepsilon}{2}
        \right)
        \appn0.
    \]
    Finally, the radius-$r$ window property gives, with probability $\appn1$,
    \[
        d_{\mathrm{TV}}\left(S_r(\xi_n),S_r(W_n,\xi_n)\right)   <   \frac{\varepsilon}{2}.
    \]
    Together with the preceding estimate and the triangle inequality,
    \[
        \dist_\TV\left(S_r(\xi_n),K_r\right)<\varepsilon.
    \]
    A union bound over the two exceptional events completes the proof.
\end{proof}
\begin{Rem} The argument is formulated here for essentially large-girth graph sequences. A corresponding version for more general unimodular random rooted limits can be obtainable by replacing the deterministic tree-ball inputs in Theorem~\ref{thm:landscape} by the corresponding rooted-limit statements.

\end{Rem}

\section{The Ising model with nonzero external field}
\label{sec:ising-field}
We now apply Theorem~\ref{thm:landscape} in a nonzero external field.
For positive field, we first show that the magnetization concentrates at its value in the plus tree measure. 
We then show that a nearly maximal root magnetization forces the law on a fixed ball to be close to that measure. These two facts give the local landscape, while negative field follows by reversing all spins.

Throughout Sections~\ref{sec:ising-field} and~\ref{sec:ising-zero-field}, $(G_n)$ denotes a sequence of $d$-regular graphs with $|V(G_n)|\to\infty$.

On a finite graph $G=(V,E)$, the ferromagnetic Ising measure with parameters
$\beta\geq0$ and $h\in\R$ is
\begin{equation}\label{eq:ising}
 \mu_{G,\beta,h}(\sigma)=\frac1{Z_G(\beta,h)}
 \exp\!\left(\beta\sum_{uv\in E}\sigma_u\sigma_v
       +h\sum_{v\in V}\sigma_v\right),
 \qquad \sigma\in\{\pm1\}^V.
\end{equation}
Let $\mu^+_{\beta,h}$ and $\mu^-_{\beta,h}$ be the plus and minus Gibbs
measures on $T_d$.  For $h\in\R$ put
\[m^\pm(\beta,h)=\E_{\mu^\pm_{\beta,h}}\sigma_o.\]

We use two standard consequences of the tree recursion. 

\begin{Lemma}[Magnetization concentration]\label{lem:mag-concentration}
Let $G_n\to T_d$ locally and  $h>0$.  If
$M_n=|V(G_n)|^{-1}\sum_v\sigma_v$ under
$\mu_{G_n,\beta,h}$, then for every $\varepsilon>0$ there are $c,C>0$ such
that
\[
 \Pp\bigl(|M_n-m^+(\beta,h)|>\varepsilon\bigr)
 \leq Ce^{-c|V(G_n)|}.
\]
For $h<0$ the analogous assertion holds with $m^-(\beta,h)$.
\end{Lemma}

\begin{proof}
Denote by $N_n$ the number of vertices of $G_n$ and let
\[
    \Phi_{G_n}(\beta,h)=\frac1{N_n}\log Z_{G_n}(\beta,h).
\]
By \cite[Theorem~2.4]{dembo2010ising}, these quantities converge to a limiting free energy $\Phi(\beta,h)$. For $h>0$, the limiting free energy is analytic in $h$, by the Lee--Yang circle theorem \cite{lee1952statistical}, and
\[
 \frac{\partial\Phi(\beta,h)}{\partial h}=m^+(\beta,h).
\]

We would like to estimate
\[
    \Pp(|M_n-m^+|\ge \varepsilon)=\Pp(M_n-m^+\ge \varepsilon)+\Pp(M_n-m^+\le -\varepsilon).
\]
To bound the two tails we use Chernov-inequality. Write $m^+=m^+(\beta,h)$ and let $\E_n$ denote expectation under $\mu_{G_n,\beta,h}$.

The moment generating function of $M_n$ is
\[
    \E_n(e^{M_n t})=\E_n(e^{\tfrac{t}{N_n}\sum_{v\in V(G_n)}\sigma_v })=\frac{\exp\left(N_n\Phi_{G_n}(\beta,h+\tfrac{t}{N_n})\right)}{\exp\left(N_n\Phi_{G_n}(\beta,h)\right)}.
\]
Now by applying Chernoff's inequality, we obtain that for any $t>0$
\[
    \Pp(M_n>m^+ +\varepsilon) \le \E_n(e^{M_n t})\exp(-t(m^+ +\varepsilon)).
\]
Taking $t=sN_n$, this means that for any $s>0$ we have
\[
\tfrac{1}{N_n}\log\Pp(M_n>m^+ +\varepsilon) \le \Phi_{G_n}(\beta,h+s)-\Phi_{G_n}(\beta,h)-s(m^+ +\varepsilon).
\]
Now we use the fact that the right hand side is converging as $n\to\infty$, i.e. for any $s,\varepsilon>0$ we have
\[
\limsup_n\tfrac{1}{N_n}\log\Pp(M_n>m^+ +\varepsilon)\le \Phi(\beta,h+s)-\Phi(\beta,h)-s\left(\frac{\partial \Phi(\beta,h)}{\partial h}+\varepsilon\right),
\]
where we used that  $\partial_h\Phi(\beta,h)=m^+(\beta,h)$.
Choose $0<s_0<h$ sufficiently small. Analyticity gives $c'>0$ such that, for $|s|\leq s_0$,
\[\left|\Phi(\beta,h+s)-\Phi(\beta,h)-s\frac{\partial \Phi(\beta,h)}{\partial h}\right|\leq c's^2.\]
thus there exists a $c>0$ such that
\[
\limsup_n\tfrac{1}{N_n}\log\Pp(M_n>m^++\varepsilon)\le \inf_{s\in(0,s_0)} -s\varepsilon+c's^2<-c
\]

Now in a similar manner we have for any $t<0$
\[
\Pp(M_n\le m^+ -\varepsilon)\le \E_n(e^{M_n t})\exp(-t(m^+ -\varepsilon)),
\]
thus for any $s<0$ we have
\[
    \frac{1}{N_n}\log\Pp(M_n\le m^+ -\varepsilon)\le \Phi_{G_n}(\beta,h+s)-\Phi_{G_n}(\beta,h)-s(m^+ -\varepsilon),
\]
and
\[
   \limsup_n \frac{1}{N_n}\log\Pp(M_n\le m^+ -\varepsilon) \le \inf_{s\in(-s_0,0)} s\varepsilon+c's^2<-c
\]
These two tail estimates give
$\Pp(|M_n-m^+|>\varepsilon)\appn0$.
\end{proof}

Recall the notation that, for a boundary condition $\tau$ outside a tree ball $B(o,R)$, we write
$\mu_R^\tau$ for the induced finite-volume Gibbs measure on the ball.

\begin{Lemma}[Stability at the maximal marginal]\label{lem:positive-stability}
Assume $\beta>0$ and $h>0$.  For every $r$ and $\varepsilon>0$ there are
$R_0$ and $\delta>0$ such that, for $R\geq R_0$ and every (possibly random)
boundary condition $\tau$,
\[
 \E_{\mu_R^\tau}\sigma_o\geq m^+(\beta,h)-\delta
 \quad\Longrightarrow\quad
 d_{\TV}\bigl(\mu_R^\tau|_{B(o,r)},
 \mu^+_{\beta,h}|_{B(o,r)}\bigr)<\varepsilon.
\]
Moreover,
\[
 \sup_\tau\E_{\mu_R^\tau}\sigma_o\leq m^+(\beta,h)+o_R(1).
\]
\end{Lemma}

\begin{proof}
We first discuss deterministic boundary conditions.  Ferromagnetic
monotonicity gives
\[
 \mu_R^\tau\preceq\mu_R^+,
\]
where $+$ denotes the all-plus boundary condition.  Since
$\mu_R^+\to\mu^+_{\beta,h}$ as $R\to\infty$, the root expectation is
bounded above by $m^+(\beta,h)+o_R(1)$, uniformly in $\tau$.  Averaging this
inequality proves the same assertion for a randomized boundary condition.

It remains to turn near-maximal root magnetization into control of a fixed
inner ball.  Suppose that this were impossible for some $r$ and
$\varepsilon$.  We could then find $R_k\to\infty$, boundary conditions
$\tau_k$, and numbers $\delta_k\downarrow0$ such that
\[
 \E_{\mu_{R_k}^{\tau_k}}\sigma_o\geq m^+-\delta_k,
 \qquad
 d_{\TV}(\mu_{R_k}^{\tau_k}|_{B(o,r)},
              \mu^+_{\beta,h}|_{B(o,r)})\geq\varepsilon.
\]
The space of spin laws on the countable tree is compact in the local weak
topology.  Passing to a weakly convergent subsequence gives a limit $\rho$. As $\rho$ is limit of boundary conditions, it is an infinite-volume Ising Gibbs measure.
Monotonicity passes to the limit and gives
$\rho\preceq\mu^+_{\beta,h}$.  The two root expectations converge, so
\[
 \E_\rho\sigma_o=m^+(\beta,h).
\]
By a standard argument (similarly to \cite[Proof of Lemma~3.2]{montanari2012weak}) this implies $\rho=\mu^+_{\beta,h}$. By Strassen's theorem, we can take a monotone coupling $X\sim\rho, Y\sim\mu^+_{\beta,h}$ such that $X\le Y$. By the DLR equations,
\[
    \E_\rho\sigma_o=
    \E\left[
        \tanh\left(h+\beta\sum_{y\sim o}X_y\right)
    \right]
    \qquad
    \E_{\mu^+_{\beta,h}}\sigma_o=
    \E\left[
        \tanh\left(h+\beta\sum_{y\sim o}Y_y\right)
    \right].
\]
The functions in the expectations are strictly increasing in each coordinate. As $X_y\le Y_y$ and the two expectations are equal, we must have $X_y=Y_y$ for every $y\sim o$ almost surely. Iterating this argument at the neighbors and their descendants in the tree we get $X=Y$ almost surely. Thus $\rho=\mu^+_{\beta,h}$.

This contradicts the assumption $ d_{\TV}(\mu_{R_k}^{\tau_k}|_{B(o,r)},
              \mu^+_{\beta,h}|_{B(o,r)})\geq\varepsilon.$

The same argument applies to randomized boundary conditions. Their mixtures satisfy the same Gibbs equations in every fixed inner ball, and the stochastic inequality $\mu_R^\tau\preceq\mu_R^+$ is preserved under averaging. Thus any subsequential limit is again a Gibbs measure dominated by $\mu^+_{\beta,h}$, and the preceding argument applies unchanged.
\end{proof}

\begin{Th}[Ising landscape, nonzero field]\label{thm:ising-nonzero}
Let $G_n\to T_d$ locally, and let
$\sigma_n\sim\mu_{G_n,\beta,h}$ with $\beta>0$ and $h\neq0$.  For every
$r$ and $\varepsilon>0$ there are $c,C>0$ such that
\[
 \Pp\!\left(d_{\TV}\bigl(S_r(\sigma_n),
 \mu^{\operatorname{sgn}(h)}_{\beta,h}|_{B(o,r)}\bigr)>
 \varepsilon\right)
 \leq Ce^{-c|V(G_n)|}.
\]
\end{Th}

\begin{proof} 
    It is enough to treat $h>0$, as the case $h<0$ follows by symmetry. Let us apply directly Theorem~\ref{thm:landscape} for the Ising model with external field with the choices
    \[
        F_o(\sigma)=\sigma_o,\qquad a_\star=m^+(\beta,h).
    \]
    and
    \[
        K_r=\{\mu^+_{\beta,h}|_{B(o,r)}\}.
    \]
    The assumption~(1) of Theorem~\ref{thm:landscape} is given by Lemma~\ref{lem:mag-concentration}, while the uniform upper bound and the stability statement in Lemma~\ref{lem:positive-stability} provide assumption~(2) and (3), respectively. 
    Hence
    \[
        \mathbb P\left(
            d_{\mathrm{TV}}\left(
                S_r(\sigma_n),
                \mu^+_{\beta,h}|_{B(o,r)}
            \right)>\varepsilon
        \right)
        \appn0.
    \]
\end{proof}

\section{The Ising model with zero external field}
\label{sec:ising-zero-field}
At zero field, spin-flip symmetry prevents magnetization from selecting
one phase. We therefore apply Theorem~\ref{thm:landscape} to edge
correlations. The equality case in \eqref{eq:mms-rigidity} will identify
the convex hull of the plus and minus tree measures. We will then use
expansion to show that a typical configuration is close to one endpoint.
Define the energy density
\[
 Q_n(\sigma)=\frac1{|E(G_n)|}\sum_{uv\in E(G_n)}\sigma_u\sigma_v.
\]
For an edge $e=\{x,y\}$ of $T_d$, set
\[
 q^+(\beta)=\E_{\mu^+_{\beta,0}}(\sigma_x\sigma_y)
             =\E_{\mu^-_{\beta,0}}(\sigma_x\sigma_y).
\]
Set $\beta_c=\operatorname{atanh}(1/(d-1))$.

We also use edge-rooted statistics.  For a nonempty set $W\subseteq E(G)$,
define
\[
 S_r^E(W,\sigma)=\frac1{|W|}\sum_{e\in W}
 \delta_{(B_G(e,r),e,\sigma|_{B_G(e,r)})},
 \qquad S_r^E(\sigma)=S_r^E(E(G),\sigma),
\]
where $B_G(e,r)$ is induced by the vertices at distance at most $r$ from an
endpoint of $e$.  For $d$-regular graphs, choosing one endpoint of the root
edge uniformly and restricting to its radius-$r$ ball maps $S_r^E(\sigma)$
to $S_r(\sigma)$, because every vertex belongs to exactly $d$ edges.  This
Markov kernel contracts total variation.

\begin{Lemma}[Edge concentration]\label{lem:energy-concentration}
Let $G_n\to T_d$ locally and let $\sigma_n$ have the zero-field Ising law at
inverse temperature $\beta>0$.  For every $\varepsilon>0$ there are
$c,C>0$ such that
\[
 \Pp\bigl(|Q_n-q^+(\beta)|>\varepsilon\bigr)
 \leq Ce^{-c|V(G_n)|}.
\]
\end{Lemma}

\begin{proof}
We use the exponential-moment argument of Lemma~\ref{lem:mag-concentration}, now varying $\beta$ rather than the external field.
Let $N_n=|V(G_n)|$ and
$\psi_n(\beta)=N_n^{-1}\log Z_{G_n}(\beta,0)$.  The pressure converges by
\cite[Theorem~2.4]{dembo2010ising} and the limiting pressure $\psi$ is
differentiable in $\beta$ for every $\beta>0$, including
$\beta=\beta_c$, and
\[
 \psi'(\beta)=\frac d2q^+(\beta),
\]
see also \cite[Section~4.2]{montanari2012weak}.
Since $|E(G_n)|=dN_n/2$, changing the inverse temperature from $\beta$ to $\beta+s$ gives the moment-generating-function identity
\begin{equation}\label{eq:energy-mgf}
 \E_{\mu_{G_n,\beta,0}}
   \exp\!\left(s\frac{dN_n}{2}Q_n\right)
 =\frac{Z_{G_n}(\beta+s,0)}{Z_{G_n}(\beta,0)}.
 \end{equation}
For $s>0$, Markov's inequality and \eqref{eq:energy-mgf} give
\begin{align*}
 \frac1{N_n}\log\Pp(Q_n\geq q^++\varepsilon)
 &\leq \psi_n(\beta+s)-\psi_n(\beta)
       -s\frac d2(q^++\varepsilon).
\end{align*}
By differentiability of $\psi$, the limit of the right-hand side is
\[
 s\frac d2q^++o(s)-s\frac d2(q^++\varepsilon)
 =-s\frac d2\varepsilon+o(s).
\]
It is therefore strictly negative for one sufficiently small fixed $s>0$,
and remains bounded away from zero for all large $n$.  Taking $s<0$, with
$\beta+s\geq0$, gives the lower tail in the same way. Thus
$\Pp(|Q_n-q^+(\beta)|>\varepsilon)\appn0$.
\end{proof}

The key rigidity input is the following theorem of Montanari, Mossel and
Sly \cite[Lemma~3.2]{montanari2012weak}: if $\rho$ is any zero-field Ising
Gibbs measure on $T_d$, then
\begin{equation}\label{eq:mms-rigidity}
 \E_\rho(\sigma_x\sigma_y)\leq q^+(\beta),
\end{equation}
and equality holds if and only if
$\rho\in\operatorname{conv}\{\mu^+_{\beta,0},
\mu^-_{\beta,0}\}$.

\begin{Lemma}[Stability at maximal edge marginal]\label{lem:zero-stability}
Fix $\beta>0$, $r$ and $\varepsilon>0$, and put
\[
 K_r=\operatorname{conv}\{\mu^+_{\beta,0}|_{B(e,r)},
 \mu^-_{\beta,0}|_{B(e,r)}\}.
\]
There are $R_0$ and $\delta>0$ such that, whenever $R\geq R_0$ and
$\rho_R^\tau$ is a finite-volume zero-field Ising measure on the tree
$B(e,R)$ with an arbitrary possibly random boundary condition,
\[
 \E_{\rho_R^\tau}(\sigma_x\sigma_y)\geq q^+(\beta)-\delta
 \quad\Longrightarrow\quad
 \dist_{\TV}(\rho_R^\tau|_{B(e,r)},K_r)<\varepsilon.
\]
Furthermore,
\[
 \sup_\tau\E_{\rho_R^\tau}(\sigma_x\sigma_y)
 \leq q^+(\beta)+o_R(1).
\]
\end{Lemma}

\begin{proof}
We give the compactness argument for both statements.

For the uniform upper bound, suppose that it failed.  Then there would be an
$\zeta>0$, radii $R_k\to\infty$, and possibly randomized boundary conditions
$\tau_k$ such that
\[
 \E_{\rho_{R_k}^{\tau_k}}(\sigma_x\sigma_y)
 \geq q^+(\beta)+\zeta.
\]
The space of probability measures on $\{\pm1\}^{V(T_d)}$ is compact in the
weak topology. By taking a convergent subsequence, we get a limit $\rho$.
As it is a limit of boundary conditions, $\rho$ is a zero-field Ising
Gibbs measure on $T_d$. The edge correlation is continuous under local weak
convergence, so
\[
 \E_\rho(\sigma_x\sigma_y)
 \geq q^+(\beta)+\zeta,
\]
contradicting \eqref{eq:mms-rigidity}.  This proves the second assertion.

For the stability assertion, argue by contradiction again.  If no $R_0$ and
$\delta$ worked, then for every $k$ we could choose $R_k\geq k$ and a boundary
condition such that
\[
 \E_{\rho_{R_k}^{\tau_k}}(\sigma_x\sigma_y)
 \geq q^+(\beta)-\frac1k,
 \qquad
 \dist_{\TV}(\rho_{R_k}^{\tau_k}|_{B(e,r)},K_r)
 \geq\varepsilon.
\]
Pass to a local weak limit as above.  The just-proved upper bound and the
displayed lower bound force
\[
 \E_\rho(\sigma_x\sigma_y)=q^+(\beta).
\]
The equality case of \eqref{eq:mms-rigidity} gives
$\rho\in\operatorname{conv}\{\mu^+_{\beta,0},\mu^-_{\beta,0}\}$.  Therefore
$\rho|_{B(e,r)}\in K_r$.  Since total variation on a fixed finite state
space is continuous, this contradicts the uniform distance being at least
$\varepsilon$.

\end{proof}

\begin{Th}[Zero-field Ising landscape]\label{thm:ising-zero}
Let $G_n\to T_d$ locally and let $\sigma_n$ have the zero-field Ising law at
inverse temperature $\beta\geq0$.  For every $r$ and $\varepsilon>0$ there
are $c,C>0$ such that
\begin{equation}\label{eq:zero-field-landscape}
 \Pp\!\left(
 \dist_{\TV}\!\left(S_r(\sigma_n),
 \operatorname{conv}\{\mu^+_{\beta,0}|_{B(o,r)},
 \mu^-_{\beta,0}|_{B(o,r)}\}\right)>\varepsilon\right)
 \leq Ce^{-c|V(G_n)|}.
\end{equation}
\end{Th}

\begin{proof}
    If $\beta=0$, then the spins are independent unbiased signs and the statement follows directly from Theorem~\ref{thm:windows} and Proposition~\ref{prop:hoeffding}. Hence assume $\beta>0$.

    Apply the edge-rooted version of Theorem~\ref{thm:landscape} with
    \[
        F_{(xy)}(\sigma)=\sigma_x\sigma_y,\qquad 
        a_\star=q^+(\beta)
    \]
    and
    \[
       K^E_r=\operatorname{conv}\left\{
            \mu^+_{\beta,0}|_{B(e,r)},
            \mu^-_{\beta,0}|_{B(e,r)}
        \right\}.
    \]
    Lemma~\ref{lem:energy-concentration} gives assumption~(1), and Lemma~\ref{lem:zero-stability} provides assumptions~(2) and (3). Hence, for every $\varepsilon>0$,
    \[
        \mathbb P\left(
            \operatorname{dist}_{\mathrm{TV}}
            \left(S_r^E(\sigma_n),K^E_r\right)>\varepsilon
        \right)
        \appn0.
    \]
    Finally choose one endpoint of the root edge uniformly and restrict to its radius-$r$ neighborhood. This defines a Markov-kernel that maps $K_r^E$ to
    \[
        \operatorname{conv}\left\{
            \mu^+_{\beta,0}|_{B(o,r)},
            \mu^-_{\beta,0}|_{B(o,r)}
        \right\}
    \]
    and contracts total variation. This proves the statement.
\end{proof}

We now use expansion to rule out spatial coexistence between the two points
of the convex hull.  The argument is deterministic once the convex-hull
conclusion of Theorem~\ref{thm:ising-zero} is known.

\begin{Lemma}[Expansion separates the two phases]
\label{lem:expansion-separates-phases}
Fix $\alpha>0$, $\beta>\beta_c$, $r\in\N$, and $\varepsilon>0$.  There are
$R\geq r$ and $\eta>0$ such that the following holds.  If $G$ is a finite
$d$-regular $\alpha$-edge expander and $\sigma\in\{\pm1\}^{V(G)}$ satisfies
\[
 \dist_{\TV}\!\left(S_{R}(\sigma),
 \operatorname{conv}\{\mu^+_{\beta,0}|_{B(o,R)},
 \mu^-_{\beta,0}|_{B(o,R)}\}\right)<\eta,
\]
then
\[
 \dist_{\TV}\!\left(S_R(\sigma),
 \{\mu^+_{\beta,0}|_{B(o,R)},
 \mu^-_{\beta,0}|_{B(o,R)}\}\right)<\varepsilon.
\]

\end{Lemma}

\begin{proof}
Put $m_\beta=\E_{\mu^+_{\beta,0}}\sigma_o>0$.  The proof uses a local rule
that detects whether a large neighborhood looks like the plus or minus phase,
and then uses expansion to show that both labels cannot occupy positive
proportions of the graph with only a small interface.

Fix an integer $L\geq r$, to be chosen sufficiently large below, and set
\[
    R=L+1.
\]

For a rooted spin-labeled radius-$L$ ball, define $F_L\in\{+,-,0\}$ as follows. Give it label $+$ if the underlying unlabelled ball is $B_{T_d}(o,L)$ and
\[
 \frac1{|B(o,L)|}\sum_{x\in B(o,L)}\sigma_x
 \geq \left(1-\frac{1}{3d}\right)m_\beta.
\]
Give it label $-$ if the underlying ball is also $B_{T_d}(o,L)$ and the same average is at most $-\left(1-\frac{1}{3d}\right)m_\beta$, and label it $0$ otherwise. Thus the label $0$ records both ambiguous spin averages and non-tree neighborhoods.

The plus state on $T_d$ is a tree-indexed two-state Markov chain.  Its
truncated correlation along a path decays geometrically.  Summing the
covariances over pairs of vertices in $B(o,L)$ gives a variance that is
$o(|B(o,L)|^2)$; therefore by Chebyshev's inequality,
\[
 \frac1{|B(o,L)|}\sum_{x\in B(o,L)}\sigma_x
 \xrightarrow[L\to\infty]{\mu^+_{\beta,0}\text{-prob.}}m_\beta.
\]
This is also the phase-detection estimate in
\cite[Lemma~3.8]{montanari2012weak}. By spin flip, the average converges to
$-m_\beta$ under $\mu^-_{\beta,0}$. Hence, for every $\rho>0$, we may choose
$L\geq r$ so large that
\begin{equation}\label{eq:phase-detector}
 \mu^+_{\beta,0}(F_L(o)\neq+)<\frac{\rho}{d+1},
 \qquad
 \mu^-_{\beta,0}(F_L(o)\neq-)<\frac{\rho}{d+1}.
\end{equation}
Define $V_+$ to be the set of vertices
$x\in V(G)$ for which $F_L(x)=+$ and $F_L(y)=+$ for every neighbor
$y\sim x$. Define $V_-$ analogously with $-$ in place of $+$. Let $V_0=V(G)\setminus(V_+\cup V_-)$ and denote the corresponding ratios $p_+=|V_+|/|V(G)|$, $p_-=|V_-|/|V(G)|$ and $p_0=1-p_+-p_-$.

These proportions are local statistics of radius $R$.
No edge joins $V_+$ to $V_-$: a neighbor of a vertex in $V_+$ has label $+$, whereas every vertex in $V_-$ has label $-$. Thus every edge leaving either set has its other endpoint in $V_0$.

Now for simplicity assume that $p_+\le p_-$, therefore $p_+\le\frac{1}{2}$. Then by the $\alpha$-expander property, $\alpha p_+\le dp_0$. Similar conclusion holds if $p_-<p_+$, only then $p_-\le \frac{d}{\alpha}p_0$. This means that if $p_0$ is small, then either $p_-$ or $p_+$ is small.

Now take a configuration $\sigma$ and assume
\[
    d_{\TV}\left(S_R(\sigma),\lambda\mu^+_{\beta,0}|_{B(o,R)}+(1-\lambda)\mu^-_{\beta,0}|_{B(o,R)}\right)<\eta.
\]
By \eqref{eq:phase-detector} and a union bound over a vertex and its $d$ neighbors, under $\mu^+_{\beta,0}$ the event defining $V_+$ has probability greater than $1-\rho$.
Similarly under $\mu^-_{\beta,0}$ it has probability less than $\rho$. 
The analogous statements hold for $V_-$. 
Moreover, under $\mu^+_{\beta,0}$ and $\mu^-_{\beta,0}$ the probability of $V_0$ is less than $\rho$. Since these are radius-$R$ events, the total-variation assumption gives
\[
    |p_+(\sigma)-\lambda|<\rho+\eta,\qquad
    |p_-(\sigma)-(1-\lambda)|<\rho+\eta,\qquad
    p_0(\sigma)<\rho+\eta.
\]
By the expansion argument above,
\[
    \min\{p_+(\sigma),p_-(\sigma)\}\leq \frac d\alpha p_0(\sigma),
\]
and hence
\[
\min\{\lambda,1-\lambda\}
\leq \left(1+\frac d\alpha\right)(\rho+\eta).
\]
Therefore
\begin{align*}
    \dist_{\TV}\left(S_R(\sigma),
    \{\mu^+_{\beta,0}|_{B(o,R)},\mu^-_{\beta,0}|_{B(o,R)}\}\right)
    &\leq \eta+\min\{\lambda,1-\lambda\}\\
    &\leq \eta+\left(1+\frac d\alpha\right)(\rho+\eta).
\end{align*}

Choosing first $\rho>0$ sufficiently small, then $L$ sufficiently large so that \eqref{eq:phase-detector} holds, and finally $\eta>0$ sufficiently small makes the last expression smaller than $\varepsilon$.
Finally, restriction from radius $R$ to radius $r$ contracts total variation, and hence
\[
    \dist_{\TV}\left(S_r(\sigma),
    \{\mu^+_{\beta,0}|_{B(o,r)},\mu^-_{\beta,0}|_{B(o,r)}\}\right)
    \leq
    \dist_{\TV}\left(S_R(\sigma),
    \{\mu^+_{\beta,0}|_{B(o,R)},\mu^-_{\beta,0}|_{B(o,R)}\}\right)
    <\varepsilon.
\]

\end{proof}

\begin{Th}[Zero-field landscape on expanders]
\label{thm:ising-zero-expander}
Let $G_n\to T_d$ locally, suppose that every $G_n$ is an $\alpha$-edge
expander for some $\alpha>0$, and let $\sigma_n$ have the zero-field Ising
law at inverse temperature $\beta\geq0$.  For every $r$ and
$\varepsilon>0$ there are $c,C>0$ such that
\begin{equation}\label{eq:zero-field-expander-landscape}
 \Pp\!\left(
 \dist_{\TV}\!\left(S_r(\sigma_n),
 \{\mu^+_{\beta,0}|_{B(o,r)},
 \mu^-_{\beta,0}|_{B(o,r)}\}\right)>\varepsilon\right)
 \leq Ce^{-c|V(G_n)|}.
\end{equation}
\end{Th}

\begin{proof}
If $\beta\leq\beta_c$, the plus and minus Gibbs measures coincide.  The
convex set in Theorem~\ref{thm:ising-zero} is then a singleton, so that theorem
is exactly the desired assertion.

Suppose $\beta>\beta_c$. Choose $R$ and $\eta$ from Lemma~\ref{lem:expansion-separates-phases}, and apply Theorem~\ref{thm:ising-zero} at radius $R$ with tolerance $\eta/2$. Outside an exponentially unlikely event, the hypothesis of the lemma holds, giving the desired conclusion at radius $r$.
\end{proof}

\begin{Rem}
The nonzero-field conclusion in Theorem~\ref{thm:ising-nonzero} needs no
expansion: the field already selects one extremal state.  Expansion is needed
here precisely because the effective field at the random-cluster transition
is zero.  A related conditional pure-phase statement appears in
\cite{montanari2012weak}.
\end{Rem}

Combining Theorem~\ref{thm:ising-zero} with
Corollary~\ref{cor:percolated-ising} gives the zero-field percolated Ising
result needed in Section~\ref{sec:rc-transfer}; on expanders use
Theorem~\ref{thm:ising-zero-expander} for the two-point strengthening.

\section{Percolated Ising models}\label{sec:percolated-ising}
To compare the Ising and random-cluster models, we need to add edge labels to the spin configurations. In this section we show that independent edge decorations, conditional on the spins, preserve
exponential concentration of the local landscape. 
This will allow us to use the Ising results of Sections~\ref{sec:ising-field} and~\ref{sec:ising-zero-field} in Section~\ref{sec:rc-transfer}.

Fix probabilities $p_{++},p_{+-}=p_{-+},p_{--}\in[0,1]$.  A
\emph{percolated Ising configuration} is obtained by first sampling an Ising
configuration $\sigma$, and then, conditionally on $\sigma$, retaining each
edge $uv$ independently with probability $p_{\sigma_u\sigma_v}$.  We denote
the resulting joint vertex-edge labeling by $(\sigma,A)$, and write
$\widetilde\mu^\pm$ for the laws obtained by applying the same rule
to the tree measures $\mu^\pm$.

We will use that Markov kernels contract total variation. More precisely, if $K$ is a Markov kernel
from a finite set $\Sigma$ to a finite set $\Omega$, and
$\widetilde\mu_i(\sigma,\omega)=\mu_i(\sigma)K(\sigma,\omega)$, then
\begin{equation}\label{eq:same-kernel-tv}
 d_{\TV}(\widetilde\mu_1,\widetilde\mu_2)
 =d_{\TV}(\mu_1,\mu_2).
\end{equation}
Indeed, on a finite space both sides are one half of the corresponding
$\ell^1$ distance, and summing $K(\sigma,\omega)$ over $\omega$ gives one. Summing next over $\sigma$ and using the triangle inequality gives
\[
 d_{\TV}(\mu_1K,\mu_2K)\leq d_{\TV}(\mu_1,\mu_2).
\]

\begin{Prop}[Local stochastic decorations]\label{prop:decoration}
Suppose that random finite-alphabet labelings $\sigma_n$ on bounded-degree
graphs satisfy, for every fixed $r$ and $\varepsilon>0$,
\[
 \Pp\bigl(\dist_{\TV}(S_r(\sigma_n),K_r)>\varepsilon\bigr)
 \leq Ce^{-c|V(G_n)|},
\]
where $K_r$ is nonempty and compact.  Decorate the edges independently,
conditionally on $\sigma_n$, by a rule depending only on the endpoint labels.
If $\widetilde K_r$ is the image of $K_r$ under this local decoration kernel,
then the decorated labelings $\widetilde\sigma_n$ satisfy
\[
 \Pp\bigl(\dist_{\TV}(S_r(\widetilde\sigma_n),
 \widetilde K_r)>\varepsilon\bigr)
 \leq C'e^{-c'|V(G_n)|}.
\]
\end{Prop}

\begin{proof}
Fix a target error $\varepsilon>0$.  By Theorem~\ref{thm:windows}, choose one window $W_n$ simultaneously for the undecorated and decorated laws, making all window errors at most $\varepsilon/16$ outside exponentially unlikely events. Choose its separation radius so that the sets of edges appearing in the radius-$r$ neighborhoods of distinct centers are disjoint. Applying the assumed landscape bound with tolerance $\varepsilon/16$, the triangle inequality gives
\[
 \Pp\bigl(\dist_\TV(S_r(W_n,\sigma_n),K_r)
          \geq\varepsilon/4\bigr)\appn0.
\]

Let $\mathcal K_r$ denote the Markov kernel that takes an undecorated rooted
radius-$r$ type and independently decorates all edges visible in that type.
On the event
\[
 \dist_{\TV}(S_r(W_n,\sigma_n),K_r)<\varepsilon/4,
\]
choose $\kappa\in K_r$ with
$d_{\TV}(S_r(W_n,\sigma_n),\kappa)<\varepsilon/4$.  Conditional on the full
labeling $\sigma_n$, the decorated neighborhoods centered at $W_n$ are
independent.  Their average conditional law is
\[
 S_r(W_n,\sigma_n)\mathcal K_r.
\]
Since Markov kernels contract total variation,
\[
 d_{\TV}\bigl(S_r(W_n,\sigma_n)\mathcal K_r,
                 \kappa\mathcal K_r\bigr)<\varepsilon/4,
\]
and $\kappa\mathcal K_r\in\widetilde K_r$ by definition.

Since $|W_n|$ is a positive proportion of $N_n$,
Proposition~\ref{prop:hoeffding}, conditionally on $\sigma_n$, shows that
the empirical law of the independently decorated window neighborhoods differs
from its average conditional law by at most $\varepsilon/4$ with conditional
probability $\appn1$, uniformly in $\sigma_n$.  The assumed
undecorated landscape estimate controls the complementary event, and the
decorated window property changes the statistic on $W_n$ to the statistic on
all vertices at a final cost of at most $\varepsilon/4$.  The triangle
inequality proves the result after adjusting the constants.
\end{proof}

\begin{Cor}[Percolated Ising landscape]\label{cor:percolated-ising}
Under the hypotheses of Theorem~\ref{thm:ising-nonzero}, the percolated Ising
landscape is exponentially concentrated about the correspondingly
percolated tree Gibbs measure.  If instead the Ising landscape is
exponentially close to
\[
 \operatorname{conv}\{\mu^+|_{B(o,r)},\mu^-|_{B(o,r)}\},
\]
then the
percolated landscape is exponentially close to
\[
 \operatorname{conv}\{\widetilde\mu^+|_{B(o,r)},
 \widetilde\mu^-|_{B(o,r)}\}.
\]
If the Ising landscape is exponentially close to the two-point set
$\{\mu^+|_{B(o,r)},\mu^-|_{B(o,r)}\}$, then the percolated landscape is
exponentially close to
$\{\widetilde\mu^+|_{B(o,r)},\widetilde\mu^-|_{B(o,r)}\}$.
\end{Cor}

\begin{proof}
Apply Proposition~\ref{prop:decoration}.  The local kernel is affine, so it
maps the indicated convex hull onto the convex hull of the two images.
It also maps the indicated two-point set onto the two-point set of images.
\end{proof}

\section{Transfer to the random-cluster model}
\label{sec:rc-transfer}
We now transfer the percolated Ising landscape results to the random-cluster model. We first put both models on the same space by coloring the random-cluster components. Their weights agree on trees, and the remaining discrepancy is subexponential on our graph sequences.
We then identify the corresponding Ising parameters and tree measures. Together, these steps will prove Theorem~\ref{thm:main}.

\subsection{Colored random clusters and percolated two-spin models}

Fix a finite graph $G=(V,E)$ and $q>2$, $w>0$.  A pair
$(A,\sigma)\in2^E\times\{+,-\}^V$ is \emph{compatible} if $\sigma$ is
constant on every connected component of $(V,A)$.  Let $\Omega_G$ be the set
of compatible pairs.  For a connected component $C$, write $v(C)$ and
$e(C)$ for its numbers of vertices and open edges.  It is a tree component
when $e(C)=v(C)-1$ and a cyclic component when $e(C)\geq v(C)$.

The \emph{colored random-cluster model} is obtained by first sampling
$A\sim\phi_{G,q,w}$ and then coloring its components independently as
follows:
\begin{itemize}
 \item a tree component is colored $+$ with probability $1/q$ and $-$ with
 probability $(q-1)/q$;
 \item a cyclic component $C$ is colored $+$ with probability
 \[
  \frac1{1+(q-1)^{v(C)-e(C)}}
 \]
 and is colored $-$ with the complementary probability.
\end{itemize}
To obtain the component weights, start with the random-cluster contribution
$qw^{e(C)}$ of a component $C$ and multiply it by its conditional color
probability.  For a tree this gives
\[
 qw^{e(C)}\frac1q=w^{e(C)},
 \qquad
 qw^{e(C)}\frac{q-1}{q}=w^{e(C)}(q-1).
\]
For a cyclic component put $a_C=(q-1)^{v(C)-e(C)}$.  Its two color
probabilities are $1/(1+a_C)$ and $a_C/(1+a_C)$, respectively.  Thus the
unnormalized weight on $\Omega_G$ factors over components according to
\begin{equation}\label{eq:crc-component-weight}
\begin{array}{c|cc}
 &+&-\\ \hline
 C\text{ a tree}
 &w^{e(C)}&w^{e(C)}(q-1)\\[2mm]
 C\text{ cyclic}
 &\displaystyle w^{e(C)}\frac{q}{1+(q-1)^{v(C)-e(C)}}
 &\displaystyle w^{e(C)}(q-1)^{v(C)-e(C)}
       \frac{q}{1+(q-1)^{v(C)-e(C)}}.
\end{array}
\end{equation}
We denote the resulting unnormalized joint weight by
$\wt_{\mathrm{cRC}}(A,\sigma)$.
In both rows, summing the two color weights gives $qw^{e(C)}$.  Multiplying
over components recovers $q^{k(V,A)}w^{|A|}$, so the projection of the colored
model onto $A$ is exactly $\phi_{G,q,w}$.

Now consider the two-spin model with interaction matrix and vertex weights
\begin{equation}\label{eq:two-spin-data}
 M_{q,w}=\begin{pmatrix}1+w&1\\[1mm]1&1+\dfrac{w}{q-1}\end{pmatrix},
 \qquad
 b_{q}=\begin{pmatrix}1\\q-1\end{pmatrix}.
\end{equation}
Here the weight of a spin configuration is $\prod_{v\in V}(b_q)_{\sigma_v}\prod_{uv\in E}(M_{q,w})_{\sigma_u\sigma_v}$.
After sampling its spin configuration, retain a $++$ edge with probability
\[
 p_{++}=\frac{w}{1+w},
\]
retain a $--$ edge with probability
\[
 p_{--}=\frac{w}{q-1+w},
\]
and never retain a mixed edge.  We call the resulting joint law the \emph{percolated two-spin model} and denote it by $\widetilde\mu_G$.
On $d$-regular graphs, we will identify its spin marginal with an Ising model.
Here is the cancellation behind its joint weight.  For a $++$ edge,
\[
 (1+w)p_{++}=w,
 \qquad
 (1+w)(1-p_{++})=1.
\]
For a $--$ edge,
\[
 \left(1+\frac{w}{q-1}\right)p_{--}=\frac{w}{q-1},
 \qquad
 \left(1+\frac{w}{q-1}\right)(1-p_{--})=1.
\]
A mixed edge is always closed and has interaction weight one.  Therefore
every open $++$ edge contributes $w$, every open $--$ edge contributes
$w/(q-1)$, and all closed edges contribute one.  The vertex weights give one
factor $q-1$ for every minus vertex.  Since compatibility forces every open
component to have a constant spin, the resulting unnormalized weight is
\begin{equation}\label{eq:pis-weight}
 \wt_{\mathrm{pIS}}(A,\sigma)
 =\prod_{C:\,\sigma(C)=+}w^{e(C)}
  \prod_{C:\,\sigma(C)=-}
  \left(\frac{w}{q-1}\right)^{e(C)}(q-1)^{v(C)}.
\end{equation}
In particular, it has the component weights
\begin{equation}\label{eq:pis-component-weight}
\begin{array}{c|cc}
 &+&-\\ \hline
 C\text{ a tree}&w^{e(C)}&w^{e(C)}(q-1)\\[1mm]
 C\text{ cyclic}&w^{e(C)}&w^{e(C)}(q-1)^{v(C)-e(C)}.
\end{array}
\end{equation}

Note these two tables, Table~\ref{eq:crc-component-weight} and Table~\ref{eq:pis-component-weight}, have similar values, except the second row is scaled a little. As we will see later, it is not a problem at all.

\begin{Lemma}[Projection contracts total variation]\label{lem:projection-tv}
If $\pi:X\to Y$ is a map between finite spaces and $\rho_1,\rho_2$ are
probability measures on $X$, then
\[
 d_{\TV}(\pi_*\rho_1,\pi_*\rho_2)
 \leq d_{\TV}(\rho_1,\rho_2).
\]
\end{Lemma}

\begin{proof}
Sum the signed measure $\rho_1-\rho_2$ over the fibers of $\pi$ and use the
triangle inequality.
\end{proof}

\subsection{Comparison of the weights}

Let $N_{\mathrm{cyc}}(A)$ be the number of cyclic connected components of
$(V,A)$.

\begin{Lemma}[Component-weight comparison]\label{lem:weight-comparison}
For every $(A,\sigma)\in\Omega_G$,
\begin{equation}\label{eq:weight-comparison}
 \wt_{\mathrm{pIS}}(A,\sigma)
 \leq \wt_{\mathrm{cRC}}(A,\sigma)
 \leq q^{N_{\mathrm{cyc}}(A)}\wt_{\mathrm{pIS}}(A,\sigma).
\end{equation}
If $g\geq3$, then
\begin{equation}\label{eq:number-cyclic-components}
 N_{\mathrm{cyc}}(A)\leq \frac{|V(G)|}{g}+L(G,g).
\end{equation}
Here $L(G,g)$ denotes the number of cycles in $G$ of length less than $g$.
\end{Lemma}

\begin{proof}
The weights in \eqref{eq:crc-component-weight} and
\eqref{eq:pis-component-weight} agree for a tree component.  For a cyclic
component $C$, divide the colored random-cluster entry by the percolated
two-spin entry in the same column.  In either color the ratio is
\[
 r(C)=\frac{q}{1+(q-1)^{v(C)-e(C)}}.
\]
For a cyclic component, $e(C)\geq v(C)$, so $v(C)-e(C)\leq0$.  Because
$q-1>1$,
\[
 0<(q-1)^{v(C)-e(C)}\leq1.
\]
Consequently $q/2\leq r(C)<q$.  In particular, since $q>2$,
$1\leq r(C)\leq q$.  Multiplication over the cyclic components, with ratio
one on every tree component, gives
\[
 1\leq\frac{\wt_{\mathrm{cRC}}(A,\sigma)}
                 {\wt_{\mathrm{pIS}}(A,\sigma)}
 \leq q^{N_{\mathrm{cyc}}(A)},
\]
which is \eqref{eq:weight-comparison}.

For \eqref{eq:number-cyclic-components}, split the cyclic components into
those with at least $g$ vertices and those with fewer than $g$ vertices.
There are at most $|V(G)|/g$ of the former.  Each of the latter contains a
cycle.  A connected graph on fewer than $g$ vertices contains a simple cycle
of length strictly less than $g$.  Distinct components contain disjoint, and
hence distinct, cycles.  By the definition of $L(G,g)$, there are at most
$L(G,g)$ such components.  Adding the two bounds proves
\eqref{eq:number-cyclic-components}.
\end{proof}

Let $\widetilde\phi_G$ denote the colored random-cluster law and retain
$\widetilde\mu_G$ for the percolated two-spin law.

\begin{Cor}[Radon--Nikodym comparison]\label{cor:rn-comparison}
For every $g\geq3$, with
\[
 Q_G(g)=q^{|V(G)|/g+L(G,g)},
\]
one has pointwise on $\Omega_G$
\begin{equation}\label{eq:rn-bounds}
 Q_G(g)^{-1}
 \leq\frac{d\widetilde\phi_G}{d\widetilde\mu_G}
 \leq Q_G(g).
\end{equation}
Equivalently, for every event $B\subseteq\Omega_G$,
\begin{equation}\label{eq:event-comparison}
 Q_G(g)^{-1}\widetilde\mu_G(B)
 \leq\widetilde\phi_G(B)
 \leq Q_G(g)\widetilde\mu_G(B).
\end{equation}
\end{Cor}

\begin{proof}
Let $Z_{\mathrm{cRC}}$ and $Z_{\mathrm{pIS}}$ be the two normalizing
constants.  Lemma~\ref{lem:weight-comparison} and
\eqref{eq:number-cyclic-components} give, pointwise,
\[
 1\leq\frac{\wt_{\mathrm{cRC}}}{\wt_{\mathrm{pIS}}}\leq Q_G(g).
\]
Summing this inequality over $\Omega_G$ gives the same bounds for the ratio of
partition functions:
\[
 1\leq\frac{Z_{\mathrm{cRC}}}{Z_{\mathrm{pIS}}}\leq Q_G(g).
\]
The normalized Radon--Nikodym derivative is
\[
 \frac{d\widetilde\phi_G}{d\widetilde\mu_G}(A,\sigma)
 =\frac{\wt_{\mathrm{cRC}}(A,\sigma)}
        {\wt_{\mathrm{pIS}}(A,\sigma)}
  \frac{Z_{\mathrm{pIS}}}{Z_{\mathrm{cRC}}}.
\]
Combining the two pairs of bounds proves \eqref{eq:rn-bounds}.  Integrating
the derivative over an event $B$ gives \eqref{eq:event-comparison}.
\end{proof}

\begin{Prop}[Exponential equivalence]\label{prop:exponential-equivalence}
Let $(G_n)$ be essentially large-girth.  For events
$B_n\subseteq\Omega_{G_n}$, the following are equivalent:
\begin{enumerate}
 \item $\widetilde\mu_{G_n}(B_n)\leq Ce^{-c|V(G_n)|}$ for some $c,C>0$;
 \item $\widetilde\phi_{G_n}(B_n)\leq C'e^{-c'|V(G_n)|}$ for some
 $c',C'>0$.
\end{enumerate}
\end{Prop}

\begin{proof}
Follows from Corollary \ref{cor:rn-comparison}, as the Radon--Nikodym weights are uniformly subexponential: for a slow enough $g(n)\to\infty$ sequence we also have $\frac{L(G_n,g(n))}{|V(G_n)|}\to0$, thus \begin{equation*}
    \frac{1}{|V(G_n)|}\ln q^{|V(G_n)|/g(n)+L(G_n,g(n))}=\left[\frac{1}{g(n)}+\frac{L(G_n,g(n))}{|V(G_n)|}\right]\ln q\to0.
\end{equation*}
Thus $Q_{G_n}(g(n))=\exp(o(N_n))$, and \eqref{eq:event-comparison} gives
\[
 \widetilde\mu_{G_n}(B_n)\appn0
 \quad\Longleftrightarrow\quad
 \widetilde\phi_{G_n}(B_n)\appn0.
\]
\end{proof}

This is the point at which essential large girth, rather than merely local
tree structure in a fixed radius, is used quantitatively.  It is also the
reason for keeping track of the number of short cycles in
\eqref{eq:number-cyclic-components}.

\subsection{2-spin models are Ising models on regular graphs}
Ferromagnetic Ising models are well understood on locally tree-like $d$-regular graphs \cite{dembo2010ising,montanari2012weak}. Ising models are 2-spin models with interaction matrix and external field \begin{equation}\label{eq:ising-two-spin-data}
 M=\begin{pmatrix}
 e^\beta&e^{-\beta}\\e^{-\beta}&e^\beta\end{pmatrix},
 \qquad
 b=\begin{pmatrix}e^h\\e^{-h}\end{pmatrix}.
\end{equation}

It is possible to modify the weights of 2-spin graphs on $d$-regular graphs such that the models do not change:
\begin{equation}\label{eq:two-spin-rescaling}
 \left[\begin{pmatrix}a_{00}&a_{1,0}\\a_{1,0}&a_{1,1}\end{pmatrix},
 \begin{pmatrix}x\\y\end{pmatrix}\right]\longrightarrow \left[\begin{pmatrix}a_{00}\textbf{t}^2&a_{1,0}\textbf{tz}\\a_{1,0}\textbf{tz}&a_{1,1}\textbf{z}^2\end{pmatrix},
 \begin{pmatrix}x/\textbf{t}^d\\y/\textbf{z}^d\end{pmatrix}\right],\text{or}\  \left[\begin{pmatrix}a_{00}\textbf{u}&a_{1,0}\textbf{u}\\a_{1,0}\textbf{u}&a_{1,1}\textbf{u}\end{pmatrix},
 \begin{pmatrix}x\textbf{v}\\y\textbf{v}\end{pmatrix}\right]\
\end{equation}

for any $t,z,u,v$ positive real numbers. The first kind of step only works on $d$-regular graphs. The second kind of step scales the model, it changes the partition function, but does not change the probability distribution. 

Using
transformations of these kinds, we can obtain the Ising model
\eqref{eq:ising-two-spin-data} from the two-spin model \[ M_{q,w}=\begin{pmatrix}1+w&1\\[1mm]1&1+\dfrac{w}{q-1}\end{pmatrix},\ 
 b_{q}=\begin{pmatrix}1\\q-1\end{pmatrix}.\]

 By solving and substituting \begin{equation*}
     \left(\frac{t}{z}\right)^2=\frac{1+\frac{w}{q-1}}{1+w},\quad tz=1,\quad u=\frac{1}{\sqrt{a_{00}}t},\quad v^2=\frac{(tz)^d}{q-1}
 \end{equation*}
 we get a spin model of the form \[\left[\begin{pmatrix}a&1/a\\1/a&a\end{pmatrix},
 \begin{pmatrix}b\\1/b\end{pmatrix}\right]\] which is Ising model with $\beta=\log a$ and $h=\log b$. As the sign of the determinant does not change in these steps, $a>1$, making it a ferromagnetic Ising model with $\beta>0$.

Solving these equations and taking logarithms gives
\begin{equation}\label{eq:effective-parameters}
 \beta_{q,w}=\frac14\log\!\left((1+w)
 \left(1+\frac{w}{q-1}\right)\right),
 \qquad
 h_{q,w}=\frac d4\log\!\left(
 \frac{1+w}{1+\frac w{q-1}}\right)-\frac12\log(q-1).
\end{equation}
A simple calculation also shows that 
the external field $h_{q,w}$ is strictly increasing in $w$ and
\begin{equation}\label{eq:field-sign}
 h_{q,w}\begin{cases}
 <0,&\textrm{if }w<w_c(d,q),\\
 =0,&\textrm{if }w=w_c(d,q),\\
 >0,&\textrm{if }w>w_c(d,q).
 \end{cases}
\end{equation}
\begin{Rem}\label{rem:phase-correspondence_pos}
  On a $d$-regular finite graph, the corresponding 2-spin models and ferromagnetic Ising models coincide. The same thing happens on the $d$-regular tree with finite radius boundary condition, whenever the condition $\tau$ is a random coloring on the boundary. This also means that the $(+)$ and $(-)$-boundary condition infinite volume Gibbs measures are the same in both models. 
  However, the free boundary condition measure may be different, as ''it does not live on a $d$-regular graph''. As we will see, the free measure of the 2-spin model always coincides with the $(-)$-boundary condition Gibbs measure of the Ising model if $w<\tfrac{q}{d-2}$.
\end{Rem}

\begin{Prop}\label{prop:phase-correspondence_neg}
    For every $q>2$ and $0<w<q/(d-2)$, the free measure of the two-spin model given by \eqref{eq:two-spin-data} equals the minus-boundary Ising Gibbs measure  with parameters given by \eqref{eq:effective-parameters}.
\end{Prop}
\begin{proof}

     By the standard correspondence between tree recursions and translation-invariant Markov Gibbs measures \cite[Section~2.3, Eq.~(2.7)]{sly2014counting}, these measures are parametrized by the positive solutions of
    \begin{equation}\label{eq:boundary-law}
        R=
        \left(
            \frac{(1+w)R+q-1}{R+w+q-1}
        \right)^{d-1}.
    \end{equation}
    In the corresponding tree recursion \cite[Definition~2.2, Eq.~(2.1)]{sly2014counting}, applied to \eqref{eq:two-spin-data}, we use $R=(q-1)Z_+/Z_-$,
    where $Z_\pm$ are the partition functions of a finite rooted tree whose leaves are all at the same depth and whose other vertices each have $d-1$ children, with root spin fixed to $\pm$ and including the root's vertex weight.

    Under the rescaling transformations above, the smallest and largest fixed points correspond to the minus and plus Ising Gibbs measures, respectively.
    Indeed, the probability of a plus spin at the root is strictly increasing in $R$, as follows from the marginal formula \cite[Eq.~(2.6)]{sly2014counting}, while these Gibbs measures belong to this family and are stochastically minimal and maximal, respectively; see \cite[Section~2.3]{sly2014counting} and the discussion following \cite[Definition~1.6]{sly2014counting}.

    For free boundary conditions a leaf has $Z_+=1$ and $Z_-=q-1$, so the initial value is $R=1$, and indeed $R=1$ is a fixed point of \eqref{eq:boundary-law}. We only have to check that it is the smallest positive fixed point when $w<q/(d-2)$.

    Let $x=R^{1/(d-1)}$. Then \eqref{eq:boundary-law} is equivalent to
    \[
        (x-1)\left(
            x^{d-1}+q-1-w\sum_{j=1}^{d-2}x^j
        \right)=0.
    \]

    For $0<x<1$ and $1\le j\le d-2$ we have
    \[
        (1-x^j)(1-x^{d-1-j})>0, 
    \]
    or equivalently
    \[
        x^j+x^{d-1-j}<1+x^{d-1}.
    \]
    This means that 
    \[
         \sum_{j=1}^{d-2}x^j
         =\frac12\sum_{j=1}^{d-2}(x^j+x^{d-1-j})
         <\frac{d-2}{2}(1+x^{d-1}).
    \]
    Since $w<q/(d-2)$, this implies
    \[
         w\sum_{j=1}^{d-2}x^j<\frac q2(1+x^{d-1}),
    \]
    and 
    \[
        x^{d-1}+q-1-w\sum_{j=1}^{d-2}x^j>x^{d-1}+q-1-\frac{q}{2}(1+x^{d-1})=(\frac{q}{2}-1)(1-x^{d-1})>0.
    \]
    Thus there is no positive solution $R<1$, so $R=1$ is the smallest positive fixed point.

    Consequently the free two-spin Gibbs measure coincides with the minus Ising Gibbs measure with parameters \eqref{eq:effective-parameters}.
\end{proof}

\subsection{Identification of the tree measures}
It remains to identify the edge laws obtained from the two-spin tree measures. 
For free boundary conditions, the component weights agree exactly on every finite tree, while wired boundary conditions introduce cycles.
We will use an approximation in which all cycles lie in the boundary component and that component is asymptotically colored plus.

Let $\widetilde\mu^{\f}_{q,w}$ be the percolated weak limit of the two-spin
model \eqref{eq:two-spin-data} on finite tree balls with free boundary, and
let $\widetilde\mu^+_{q,w}$ be its percolated plus-boundary Gibbs measure.

\begin{Prop}\label{prop:identify-tree-measures}
For $q>2$ and $w>0$,
\begin{equation}\label{eq:identify-tree-measures}
 \pi_*\widetilde\mu^{\f}_{q,w}=\nu^{\f}_{q,w},
 \qquad
 \pi_*\widetilde\mu^+_{q,w}=\nu^{\w}_{q,w},
\end{equation}
where $\pi$ forgets the vertex colors in a configuration.
\end{Prop}

\begin{proof}
\emph{Step 1: the free case.}
On a finite tree, every open component is a tree.  Hence the two
component-weight tables \eqref{eq:crc-component-weight} and
\eqref{eq:pis-component-weight} agree entry by entry.  The colored laws are
therefore identical.  After forgetting the colors,
their common edge marginal is the free random-cluster measure on that finite
tree.  Taking an increasing sequence of tree balls and then restricting to
any fixed ball about $o$ proves
\[
 \pi_*\widetilde\mu^{\f}_{q,w}=\nu^{\f}_{q,w}.
\]

\emph{Step 2: a finite wired approximation.}
Let $T_n=B_{T_d}(o,n)$ and form a multigraph $H_n$ by adding a vertex $a_n$
and joining every leaf of $T_n$ to $a_n$ by $d-1$ parallel edges.  Equivalently,
start with $B_{T_d}(o,n+1)$ and identify all vertices in its outer sphere to
one vertex $a_n$.  Thus the ordinary random-cluster measure on $H_n$, viewed
inside $T_n$, is precisely the finite-volume random-cluster measure with wired
outer boundary.  It follows directly from the definition of the wired
infinite-volume state that, on every fixed neighborhood of $o$, this measure
converges to $\nu^{\w}_{q,w}$.

Let $\widetilde\phi_n$ and $\widetilde\mu_n$ be respectively the colored
random-cluster and percolated two-spin laws on $H_n$.  We shall prove that
these two joint laws become asymptotically identical in total variation.

\emph{Step 3: the boundary component has large cycle rank.}
For a connected graph $C$, write
$\exc(C)=e(C)-v(C)+1$ for its cycle rank.  Let $\mathcal B_n$ be the event
that the open component $C(a_n)$ satisfies $\exc(C(a_n))\geq n$.

For the random-cluster model, the conditional probability that an edge is
open, given all other edges, is either $w/(1+w)$ or $w/(q+w)$, according to
whether its endpoints are already connected.  Since $q\geq1$, both values are
at least
\[
 p_0=\frac{w}{q+w};
\]
therefore the random-cluster measure stochastically dominates independent
Bernoulli bond percolation of density $p_0$.

For each leaf of $T_n$, choose two of its $d-1$ parallel edges to $a_n$.
Under Bernoulli percolation, the events that both selected edges are open are
independent over the leaves and have probability $p_0^2$.  Each successful
leaf supplies a two-edge cycle through $a_n$, and the resulting cycles are
linearly independent in the cycle space.  Hence the cycle rank of $C(a_n)$ is
at least the number of successful leaves.  There are
$d(d-1)^{n-1}$ leaves, so a Chernoff bound shows that the probability of fewer
than $n$ successes tends to zero exponentially fast in the number of leaves.
The event $\mathcal B_n$ is increasing, so stochastic domination gives
\begin{equation}\label{eq:boundary-excess}
 \widetilde\phi_n(\mathcal B_n^c)
 =\phi_{H_n,q,w}(\mathcal B_n^c)\longrightarrow0
\end{equation}
(indeed, with the same exponential scale).  The equality holds because the
edge projection of $\widetilde\phi_n$ is the random-cluster measure.

\emph{Step 4: compare the two joint laws.}
Every cycle of $H_n$ contains $a_n$, so an open subgraph has at most one
cyclic component.  Hence the unnormalized weight ratio
\[
 R_n(A,\sigma)=
 \frac{\wt_{\mathrm{cRC}}(A,\sigma)}
      {\wt_{\mathrm{pIS}}(A,\sigma)}
\]
lies in $[1,q]$.  If there is a cyclic component, it must be $C(a_n)$ and
$v(C(a_n))-e(C(a_n))=1-\exc(C(a_n))$.  Consequently, on $\mathcal B_n$,
\[
 R_n(A,\sigma)=
 \frac{q}{1+(q-1)^{1-\exc(C(a_n))}}
 =q+o(1)
\]
uniformly, because $q-1>1$ and $\exc(C(a_n))\geq n$.

The exact normalized density is
\begin{equation}\label{eq:wired-normalized-density}
 \frac{d\widetilde\phi_n}{d\widetilde\mu_n}
 =\frac{R_n}{\E_{\widetilde\mu_n}R_n}.
\end{equation}
Since $1\leq R_n\leq q$, both this density and its reciprocal are bounded by
constants depending only on $q$.  Therefore
\eqref{eq:boundary-excess} also implies
$\widetilde\mu_n(\mathcal B_n^c)\to0$.  The uniform convergence
$R_n\to q$ on $\mathcal B_n$, together with the global bound $R_n\leq q$,
then gives
\[
 \E_{\widetilde\mu_n}R_n\longrightarrow q
 \qquad\text{and}\qquad
 \E_{\widetilde\mu_n}\left|
   \frac{R_n}{\E_{\widetilde\mu_n}R_n}-1\right|\longrightarrow0.
\]
Using \eqref{eq:wired-normalized-density}, this is
\[
 \left\|\frac{d\widetilde\phi_n}{d\widetilde\mu_n}-1\right\|_{L^1(
 \widetilde\mu_n)}\longrightarrow0.
\]
Since total variation is one half of this $L^1$ distance,
\begin{equation}\label{eq:wired-tv-comparison}
 d_{\TV}(\widetilde\phi_n,\widetilde\mu_n)\longrightarrow0.
\end{equation}

\emph{Step 5: the common boundary spin is asymptotically plus.}
Conditionally on an edge configuration in $\mathcal B_n$, the colored
random-cluster rule assigns color $-$ to $C(a_n)$ with probability
\[
 \frac{(q-1)^{1-\exc(C(a_n))}}
      {1+(q-1)^{1-\exc(C(a_n))}}
 \leq(q-1)^{1-n}.
\]
Therefore
\[
 \widetilde\phi_n(\sigma(a_n)=-)
 \leq\widetilde\phi_n(\mathcal B_n^c)+(q-1)^{1-n}\longrightarrow0.
\]
It follows from \eqref{eq:wired-tv-comparison} that
$\widetilde\mu_n(\sigma(a_n)=+)\to1$.  For any probability measure $\lambda$
and event $E$ of positive probability,
$d_{\TV}(\lambda,\lambda(\,\cdot\mid E))=\lambda(E^c)$.  Hence conditioning
$\widetilde\mu_n$ on $\sigma(a_n)=+$ changes it by vanishing total variation.

Given this plus boundary spin, the two-spin spatial Markov property identifies
the law inside $T_n$ with the finite-volume plus-boundary two-spin model.
Consequently, on every fixed ball about $o$, the conditioned percolated law
converges to $\widetilde\mu^+_{q,w}$.  On the other hand, Step~2 shows that
the edge projection of $\widetilde\phi_n$ converges to
$\nu^{\w}_{q,w}$.  Combining the two vanishing total-variation differences
with Lemma~\ref{lem:projection-tv} gives
\[
 \pi_*\widetilde\mu^+_{q,w}=\nu^{\w}_{q,w}.
\]
Together with Step~1, this proves both identities.
\end{proof}

\subsection{Proof of the main theorem}

We first apply the Ising landscape results to the auxiliary model.
Proposition~\ref{prop:exponential-equivalence} then transfers the exponential bounds to the colored random-cluster law, and Proposition~\ref{prop:identify-tree-measures} identifies their edge projections.

Now we have every tool to finish the proof of the main theorem.

\begin{proof}[Proof of Theorem~\ref{thm:main}]
Let $\widetilde\mu_n$ be the percolated two-spin law on $G_n$ defined above.
Because $G_n$ is $d$-regular, its spin marginal is the Ising model with
parameters \eqref{eq:effective-parameters}.

\emph{Step 1: prove the landscape statement for the percolated two-spin
model.}
Suppose first that $w\neq w_c(d,q)$.  By
\eqref{eq:field-sign}, the effective external field is nonzero.
Theorem~\ref{thm:ising-nonzero}, followed by the decoration result
Corollary~\ref{cor:percolated-ising}, shows that the joint empirical local
statistics under $\widetilde\mu_n$ are exponentially concentrated about the
percolated extremal tree state selected by the sign of the field $h_{q,w}$.

If $w<w_c(d,q)$, then $h_{q,w}<0$. 
Since $w_c(d,q)<q/(d-2)$ by
\eqref{eq:threshold-order} (see also \cite[Lemma~3.50]{bencs2023random})
Proposition~\ref{prop:phase-correspondence_neg} identifies the selected minus Ising state with the free two-spin state.

If $w>w_c(d,q)$, then $h_{q,w}>0$. By Remark~\ref{rem:phase-correspondence_pos}, the selected plus
Ising state is the plus-boundary two-spin state.

If $w=w_c(d,q)$, then the effective field $h_{q,w}$ is zero.
Theorem~\ref{thm:ising-zero} and Corollary~\ref{cor:percolated-ising} give
exponential concentration about the convex hull of the percolated minus and
plus extremal states. Since $w_c(d,q)<q/(d-2)$,
Proposition~\ref{prop:phase-correspondence_neg} identifies the minus state
with the free two-spin state, while the plus state is the plus-boundary two-spin state.
If the graphs are $\alpha$-edge expanders,
Theorem~\ref{thm:ising-zero-expander} and the same decoration result sharpen
this to exponential concentration about the two-point set consisting of
those extremal states.

In each regime, let $\widetilde K_r$ denote the resulting target set of joint
spin/edge laws: it is a singleton off criticality, the convex hull of two
percolated extremals at criticality, and the corresponding two-point set at
criticality on expanders.  The conclusion obtained above can be written
uniformly as
\begin{equation}\label{eq:pis-final-bad-event}
 \widetilde\mu_n\bigl(
 \dist_{\TV}(S_r(\sigma,A),\widetilde K_r)>\varepsilon
 \bigr)\appn0.
\end{equation}

\emph{Step 2: replace the percolated two-spin law by the colored
random-cluster law.}
The event in \eqref{eq:pis-final-bad-event} is an event on the common
compatible state space $\Omega_{G_n}$.  Proposition
\ref{prop:exponential-equivalence} therefore transfers its exponential bound
from $\widetilde\mu_n$ to $\widetilde\phi_n$.  This is precisely where the
essentially large-girth hypothesis is used beyond fixed-radius local
tree-likeness.

\emph{Step 3: forget the colors.}
Let $\pi$ forget the vertex colors in every rooted neighborhood.  For any
probability law $\rho$ and target set $K$,
\[
 \dist_{\TV}(\pi_*\rho,\pi_*K)
 \leq\dist_{\TV}(\rho,K),
\]
because Lemma~\ref{lem:projection-tv} applies to each candidate element of
$K$ before taking the infimum.  Since $\pi$ is affine, it maps a convex hull
to the convex hull of the projected endpoints, and it maps a two-point set to
the corresponding projected two-point set.  Proposition
\ref{prop:identify-tree-measures} identifies those endpoints as
$\nu^{\f}_{q,w}$ and $\nu^{\w}_{q,w}$.  The transferred version of
\eqref{eq:pis-final-bad-event} is therefore exactly the estimate in the
applicable part of Theorem~\ref{thm:main}.  This proves parts (1)--(3),
including the expander case.
\end{proof}

\section{Convergence of finite-volume marginals}
\label{sec:probability}

Averaging Theorem~\ref{thm:main} gives convergence of the averaged local marginal away from the transition. This alone does not imply convergence at most vertices. We will use random-cluster monotonicity to show that most one-edge marginals are close to the extremal tree value. The following stability lemma then gives convergence on fixed balls.

For an edge $e$ of $T_d$, let $B(e,r)$ be the subgraph
induced by the vertices at distance at most $r$ from one of its endpoints.
Write
\[
 m^{\dagger}=\nu^{\dagger}_{q,w}(e_0\text{ is open}),
 \qquad \dagger\in\{\f,\w\},
\]
where $e_0$ is a fixed edge of $T_d$.  We use the following compactness
consequence of random-cluster monotonicity.

\begin{Lemma}[Extremal-marginal stability]\label{lem:rc-marginal-stability}
Let $q\geq1$ and $w>0$, and fix $r\in\N$ and $\varepsilon>0$.  For
$\dagger\in\{\f,\w\}$ there are $R>r$ and $\delta>0$ with the following
property.  Let $\alpha$ be a (possibly randomized) random-cluster measure on
the radius-$R$ edge-ball $B(e_0,R)$, with an arbitrary boundary partition on
its outer vertex boundary.  If every edge $e$ of this $r$-ball satisfies
\[
 \bigl|\alpha(e\text{ is open})-m^{\dagger}\bigr|<\delta,
\]
then
\[
 d_{\TV}\bigl(\alpha|_{B(e_0,r)},
 \nu^{\dagger}_{q,w}|_{B(e_0,r)}\bigr)<\varepsilon.
\]

\end{Lemma}

\begin{proof}
Random-cluster monotonicity sandwiches the measure associated with every
deterministic boundary partition between the free and wired measures on the
same edge-ball.  The same stochastic inequalities hold for a convex
combination of boundary conditions.

Suppose the assertion failed for some fixed $r,\varepsilon$ and
$\dagger$.  For each $k$ we could then choose $R_k\geq k$ and a randomized
boundary condition giving a measure $\alpha_k$ such that every edge of
$B(e_0,r)$ has open marginal within $1/k$ of $m^\dagger$, while
\[
 d_{\TV}(\alpha_k|_{B(e_0,r)},
             \nu^\dagger_{q,w}|_{B(e_0,r)})\geq\varepsilon.
\]
By compactness of probability laws on the countable edge set of $T_d$, a
convergent subsequence converges on every fixed ball to a law $\alpha_\infty$.
The finite-volume stochastic sandwiches 
pass to the limit and give
\[
 \nu^{\f}_{q,w}\preccurlyeq\alpha_\infty
 \preccurlyeq\nu^{\w}_{q,w},
\]
while continuity on the fixed radius-$r$ state space preserves the distance
at least $\varepsilon$. The assumption on all edge marginals implies
\[
 \alpha_\infty(e\text{ is open})=m^{\dagger}
 \qquad\text{for every }e\in B(e_0,r).
\]

It remains to see that equality of the edge marginals on $B(e_0,r)$ with those of the extremal measure determines the restriction to that ball.  
In the free case, take a monotone coupling of
$A^{\f}\sim\nu^{\f}_{q,w}$ and $A\sim\alpha_\infty$ with
$A^{\f}\subseteq A$.  Equal one-edge marginals give
\[
 \Pp(e\in A\setminus A^{\f})
 =\Pp(e\in A)-\Pp(e\in A^{\f})=0
\]
for each edge $e\in  B(e_0,r)$.  The union of these
null events is null, and hence $A\cap{B(e_0,r)}=A^{\f}\cap{B(e_0,r)}$ almost surely.  Therefore
$\alpha_\infty|_{B(e_0,r)}=\nu^{\f}_{q,w}|_{B(e_0,r)}$.  In the wired case, couple
$A\subseteq A^{\w}\sim\nu^{\w}_{q,w}$ and repeat the same argument.  Either
conclusion contradicts the fixed separation on $B(e_0,r)$, proving the
lemma.
\end{proof}

For $v\in V(G_n)$, let $\phi_n^{v,r}$ be the marginal of
$\phi_{G_n,q,w}$ on $B_{G_n}(v,r)$, transported to $B_{T_d}(o,r)$ whenever
the two unlabelled rooted balls are isomorphic.  The distance to the tree marginal does not depend on the chosen rooted isomorphism, since the latter is invariant under rooted automorphisms. Give $\phi_n^{v,r}$ an arbitrary value otherwise, as these vertices are declared exceptional below.

\begin{Th}[Local convergence in probability]\label{thm:conv-in-probability}
Let the assumptions of Theorem~\ref{thm:main} hold and suppose
$w\neq w_c(d,q)$.  Set $\dagger=\f$ when $w<w_c(d,q)$ and
$\dagger=\w$ when $w>w_c(d,q)$.  Then, for every $r\in\N$ and
$\varepsilon>0$,
\begin{equation}\label{eq:local-convergence-in-probability}
 \frac1{|V(G_n)|}\left|\left\{v\in V(G_n):
 d_{\TV}\bigl(\phi_n^{v,r},
 \nu^{\dagger}_{q,w}|_{B(o,r)}\bigr)>\varepsilon
 \right\}\right|\longrightarrow0.
\end{equation}
Adding vertices whose radius-$r$ neighborhood is not a tree to this exceptional set does not change the conclusion.
\end{Th}

\begin{proof}
Let
\[
 \overline m_n=\frac1{|E(G_n)|}\sum_{e\in E(G_n)}
 \phi_{G_n,q,w}(e\text{ is open}).
\]
We proceed in four steps.

\emph{Step 1: identify the average one-edge marginal.}
For a deterministic edge configuration $A$, the normalized number of open
edges can be read from $S_1(A)$:
\[
 \frac{|A|}{|E(G_n)|}
 =\frac1{d|V(G_n)|}\sum_{v\in V(G_n)}
   \#\{e\in A:v\in e\}.
\]
Equivalently, it is the average number of open edges incident to the root,
divided by $d$.  Thus it is a bounded linear functional of $S_1(A)$.  Away
from criticality, Theorem~\ref{thm:main} says that this functional converges
in probability to the corresponding value $m^\dagger$ of the tree state.
Taking expectations is legitimate because the functional lies in $[0,1]$,
and its expectation is exactly $\overline m_n$.  Hence
\begin{equation}\label{eq:mean-edge-marginal}
 \overline m_n\longrightarrow m^{\dagger}.
\end{equation}

\emph{Step 2: obtain uniform one-sided bounds on locally tree-like edges.}
Fix $L$.  All but $o(|E(G_n)|)$ edges have a radius-$L$ edge-ball
isomorphic to $B(e_0,L)$.  Condition on the configuration outside such a
ball.  The outside induces a possibly random boundary partition, which lies
between the free and wired boundary conditions.  Monotonicity therefore
gives, uniformly over these edges,
\[
 \nu^{\f,L}_{q,w}(e_0\text{ open})
 \leq \phi_{G_n,q,w}(e\text{ open})
 \leq \nu^{\w,L}_{q,w}(e_0\text{ open}),
\]
where the superscript $L$ denotes the corresponding finite edge-ball with
free or wired boundary.  The two endpoints converge as $L\to\infty$ to
$m^{\f}$ and $m^{\w}$, respectively.

\emph{Step 3: use the average to upgrade the one-sided bound to a two-sided
bound for most edges.}
Let $R$ and $\delta$ be supplied by
Lemma~\ref{lem:rc-marginal-stability}.  We claim that the set
\[
 D_n=\{e\in E(G_n):
 |\phi_{G_n,q,w}(e\text{ open})-m^{\dagger}|\geq\delta\}
\]
has size $o(|E(G_n)|)$.  To see this in the wired case, fix $\eta>0$ and
then take $L$ so large that the wired finite-volume bound above is at most
$m^{\w}+\eta$.  Apart from $o(|E(G_n)|)$ edges, this is an upper bound on
the finite-graph marginal.  Let $a_n$ be the proportion of all edges whose
marginal is at most $m^{\w}-\delta$.  Splitting the average into these edges,
the remaining locally tree-like edges, and the $o(|E(G_n)|)$ structural
exceptions gives
\[
 \overline m_n
 \leq a_n(m^{\w}-\delta)+(1-a_n)(m^{\w}+\eta)+o(1).
\]
Together with \eqref{eq:mean-edge-marginal}, this yields
\[
 \limsup_{n\to\infty}a_n\leq\frac{\eta}{\delta+\eta}.
\]
Letting $\eta\downarrow0$ proves the claim; marginals above
$m^{\w}+\delta$ are already confined to the $o(|E(G_n)|)$ exceptional
set once $\eta<\delta$.  In the free case use the lower finite-volume bound:
apart from structural exceptions, every marginal is at least
$m^{\f}-\eta$.  If a positive proportion were at least
$m^{\f}+\delta$, the average would stay above $m^{\f}$ by a positive amount.
The same calculation with inequalities reversed, followed by
$\eta\downarrow0$, proves the claim in the free case.

\emph{Step 4: pass from one-edge marginals to fixed-ball marginals.}
Because $R$ is fixed and the degrees are bounded, only $o(|E(G_n)|)$
edges have a member of $D_n$ in their radius-$R$ edge-ball.  After
also discarding the $o(|E(G_n)|)$ edges whose radius-$R$ ball is not a tree,
consider one of the remaining edges.  Disintegrating over the
configuration outside its radius-$R$ ball represents the unconditional law
inside as a convex combination of random-cluster measures with deterministic
boundary partitions; this is precisely a randomized boundary condition in
the sense of Lemma~\ref{lem:rc-marginal-stability}.  Every edge in the ball is
outside $D_n$, so each of its unconditional open marginals is within
$\delta$ of $m^{\dagger}$.
Lemma~\ref{lem:rc-marginal-stability} therefore shows
that its radius-$r$ marginal is $\varepsilon$-close to the corresponding
marginal of $\nu^{\dagger}_{q,w}$.   Projecting an edge-ball onto the
radius-$r$ ball about either endpoint contracts total variation.  Every bad vertex can be incident only to exceptional edges. 
Since each edge has two endpoints, there are at most twice as many bad vertices as exceptional edges, and hence only $o(|V(G_n)|)$ bad vertices.
This proves \eqref{eq:local-convergence-in-probability}.
\end{proof}

\section{Uniqueness of the giant}\label{sec:giant}
The local landscape controls the total number of vertices in large components, but does not immediately show that these vertices lie in one component. In this section we establish that conclusion on  expanders. 
We retain most open edges and then use Lemma~\ref{lem:expander-sprinkling} to connect the large retained components. We keep track of the free and wired events so that the same estimates also apply at criticality.

In this section we show that, along an expander
sequence, the giant component, if it exists, is unique. The main tool is
Lemma~\ref{lem:expander-sprinkling}.

\begin{Lemma}\label{lem:random_cluster_with_sparkles}
    Let $G=(V,E)$ be finite, $q\geq1$, $w>0$, and $0<p<1$.
    Let $A\sim\phi_{G,q,w}$, let $B\subseteq E$ be independent Bernoulli percolation of intensity $p$, and let $C\subseteq E$ be Bernoulli percolation of intensity $pw/(q+pw)$, independent of $(A,B)$. 
    
    Then $(A\setminus B)\cup C\preceq A$.
\end{Lemma}
\newcommand{\akept}{A_{\text{kept}}}
\newcommand{\arem}{A_{\text{removed}}}
\newcommand{\aadded}{A_{\text{added}}}
\begin{proof}
    Let  $\akept=A\setminus B$, $\arem=A\cap B$ and $\aadded=C\setminus\akept$. 
    For disjoint $A_1,A_2\subseteq E$, their joint law is
    \[
      \Pp(\akept=A_1,\arem=A_2)
      =\frac{[(1-p)w]^{|A_1|}(pw)^{|A_2|}
              q^{k(V,A_1\cup A_2)}}{Z_G^{\RC}(q,w)}.
    \]

    The idea of the proof is the following: $ \aadded|\akept\preceq\arem|\akept $, in other words, we have stochastic dominations on the conditional distribution, for almost all conditions. From this claim it follows that  $\akept\cup\aadded\preceq \akept\cup \arem$, which is exactly the statement of the lemma.

For every value $A$ of $\akept$ having positive probability, and $B\subseteq E\setminus A$,
\[
     \Pp(\arem=B\mid\akept=A) \propto[(1-p)w]^{|A|}(pw)^{|B|}q^{k(A\cup B)}\propto (pw)^{|B|} q^{k_{G/A}(B)}.
\]
This is the random-cluster model on $G/A$ with parameters $q\geq1$ and $pw$. 
Each conditional edge-opening probability is at least $pw/(q+pw)$, so this law stochastically dominates Bernoulli percolation with that intensity on $E\setminus A$.
\end{proof}

\begin{Rem}\label{rem:sprinkling-coupling}
The conditional comparison in the proof of Lemma~\ref{lem:random_cluster_with_sparkles} also gives a coupling preserving the joint law of $(A,\akept)$, in which $C$ is Bernoulli percolation of intensity $pw/(q+pw)$, independent of $\akept$, and
\[
    \akept\cup C\subseteq A
\]
almost surely. Here $C$ need not be independent of $A$. To define $C$ on all of $E$, we add independent Bernoulli labels on $\akept$.
\end{Rem}

In this section we will prove the following form of Theorem~\ref{cor:giant-intro}.
\begin{Prop}[Uniqueness of the giant]\label{thm:unique-giant}
Let $d\geq3$, $q>2$, and $w>0$.  Let $(G_n)$ be an
essentially large-girth sequence of $d$-regular $\alpha$-edge expanders for some fixed $\alpha>0$,
and put $N_n=|V(G_n)|$.
For $A_n\sim\phi_{G_n,q,w}$, let $a_n,b_n$ be the sizes of the largest and second largest components of $(V(G_n),A_n)$, by number of vertices. Set $b_n=0$ if there is only one component.
Set
\[
 \theta(w)=\nu^{\w}_{q,w}(o\leftrightarrow\infty),
\]
where $C(o)$ is the open component of the root in $T_d$.

If $w>w_c(d,q)$, then $\theta(w)>0$, and for every $\varepsilon>0$ there are $c,C>0$
such that, for all sufficiently large $n$,
\begin{equation}\label{eq:unique-giant}
 \Pp\!\left(
 \left|\frac{a_n}{N_n}-\theta(w)\right|>\varepsilon
 \ \text{or}\ b_n\geq\varepsilon N_n
 \right)\leq Ce^{-cN_n}.
\end{equation}

If $w=w_c(d,q)$, then $\theta(w)>0$ and for every $\theta(w)>\varepsilon>0$ there are $c,C>0$ such that, for all sufficiently large $n$,
\begin{gather}\label{eq:unique-giant_critical}
 \Pp\!\left(
 b_n\geq\varepsilon N_n
 \right)\leq Ce^{-cN_n},\\ \left|\Pp\left(\left|\frac{a_n}{N_n}-\theta(w)\right|>\varepsilon\right)-(1-p_n)\right|\le Ce^{-cN_n}, \\\left|\Pp\left(\frac{a_n}{N_n}>\varepsilon\right)-p_n\right|\le Ce^{-cN_n},
\end{gather}
where $p_n$ is the probability that random cluster behaves as the wired Gibbs measure (see Remark~\ref{rem:critical_rc_wired} for more details).

If $w<w_c(d,q)$, then for every $\varepsilon>0$ there are $c,C>0$
such that, for all sufficiently large $n$,
\[\Pp\!\left(
 a_n\geq\varepsilon N_n
 \right)\leq Ce^{-cN_n}.\]

\end{Prop}
\begin{Rem}\label{rem:critical_rc_wired}
    Let $W_{r,\varepsilon}$ and $F_{r,\varepsilon}$ be the events
    \[
         d_\TV\left(S_r(A_n),\nu^\w_{q,w}|_{B(o,r)}\right)<\varepsilon
         \quad\hbox{and}\quad
         d_\TV\left(S_r(A_n),\nu^\f_{q,w}|_{B(o,r)}\right)<\varepsilon,
    \]
    respectively. At $w=w_c(d,q)$, let
    $a=d_\TV(\nu^\w_{q,w}|_e,\nu^\f_{q,w}|_e)$ 
    for any fixed tree edge $e$. 
    Here $a>0$: the wired measure percolates and the free measure does not, while equality of their one-edge marginals would force equality of the measures by stochastic ordering and a monotone coupling.
    Let $p_n=\Pp(W_{1,a/2})$. The expander part of Theorem~\ref{thm:main} implies that, for every fixed $r\geq1$ and $0<\varepsilon<a/2$,
    \[
         p_n\appn\Pp(W_{r,\varepsilon}),\qquad
         \Pp(W_{r,\varepsilon})+\Pp(F_{r,\varepsilon})\appn1.
    \]

    As discussed after Theorem~\ref{thm:main}, these estimates do not determine a limiting mixture weight. The related constructions in \cite{du2025critical} allow graphs that are not exactly $d$-regular and do not settle this question under our assumptions.
    
    Nevertheless neither phase probability is exponentially small.
    This follows from the comparison with the zero-field Ising model, in addition to Theorem~\ref{thm:main}.
    At criticality, spin-flip symmetry and Theorem~\ref{thm:ising-zero-expander} give probability $1/2+O(e^{-cN_n})$ to each of the two Ising alternatives.
    Corollary~\ref{cor:percolated-ising} controls the joint spin-edge statistics. Since the spin marginal distinguishes the two alternatives, Proposition~\ref{prop:identify-tree-measures} identifies their edge projections with the wired and free alternatives, respectively.
    Thus, under the percolated two-spin law, both $W_{1,a/2}$ and its complement have probability $1/2+O(e^{-cN_n})$.

    Choose $g(n)\to\infty$ as in the proof of     Proposition~\ref{prop:exponential-equivalence}, so that $Q_{G_n}(g(n))=\exp(o(N_n))$. Corollary~\ref{cor:rn-comparison} gives
    \[
         \min\{p_n,1-p_n\}
         \geq Q_{G_n}(g(n))^{-1}\bigl(1/2-Ce^{-cN_n}\bigr).
    \]
    Consequently,
    \[
         \lim_{n\to\infty}\frac1{N_n}\log p_n
         =\lim_{n\to\infty}\frac1{N_n}\log(1-p_n)=0.
    \]    
\end{Rem}

The next lemma supplies the connection step. Its estimate is uniform over the family of disjoint vertex sets, so we can apply it after conditioning on the retained configuration.
\begin{Lemma}[\cite{krivelevich2020asymptotics}, Claim~2.3]\label{lem:expander-sprinkling}
   or every $\alpha>0$,
$d\in\N$, and $0<\varepsilon<1$, there exist $R\in\N$ and $c,C>0$
such that the following holds for every $d$-regular, $\alpha$-expander graph $G$ on $N$ vertices. 
   Let $\cS$ be a family of pairwise disjoint subsets of $V(G)$, each of size at least $R$. 
   Then the probability that there are disjoint families $\cS_1,\cS_2\subseteq \cS$, each covering at least $\varepsilon N$ many vertices, and no path between them in $H\sim G_\varepsilon$ is at most $Ce^{-cN}$.

Here $G_\varepsilon$ is the random spanning subgraph of $G$
obtained by retaining each edge independently with probability
$\varepsilon$. The fixed family $\cS$ is chosen before this
percolation is sampled.
\end{Lemma}

\begin{Lemma}\label{lem:glue_large_comp}
    Fix $q>2$ and $w>0$. For $p\in[0,1]$, let $\nu^\w_p$ be the law obtained from $\nu^\w_{q,w}$ by independently retaining each open edge with probability $p$, and put
    \[
        \Theta_p(w)=\nu^\w_p(o\leftrightarrow\infty).
    \]
    Then $\Theta_p(w)\to\Theta_1(w)$ as $p\uparrow1$. Moreover, for $w\ge w_c(d,q)$ we have $\theta(w)=\Theta_1(w)>0$.
\end{Lemma}
\begin{proof}
    By Proposition~\ref{prop:identify-tree-measures}, $\nu^\w_{q,w}$ is the edge marginal of the percolated plus-boundary two-spin measure. 
    Every open edge joins vertices of the same spin.
    Moreover, by the tree Markov property, conditionally on the spin at a vertex, the configurations in its different branches are independent.
    
    For $s\in\{+,-\}$, let $0<\lambda_s<1$ be the probability that a specified incident edge is open, given that the vertex has spin $s$.
    After independently retaining each open edge with probability $p$, this probability becomes $p\lambda_s$.
    
    Let $z_s(p)$ be the probability that one specified branch does not connect a vertex of spin $s$ to infinity.
    This happens when the first edge is closed, or when it is open but none of the remaining $d-1$ branches connects its other endpoint to infinity. Therefore,
    \[
        z_s(p)=1-p\lambda_s+p\lambda_s z_s(p)^{d-1}.
    \]
    Applying the same calculation to finite-depth branches and letting their depth increase shows that $z_s(p)$ is the smallest solution of this equation in $[0,1]$.
    
    Write $\pi_s$ for the probability that the root has spin $s$.
    Since the root has $d$ branches, their conditional independence gives
    \[
        \Theta_p(w)=
        \sum_{s\in\{+,-\}}\pi_s\bigl(1-z_s(p)^d\bigr).
    \]
    Thus, it is enough to show that $z_s(p)\to z_s(1)$ for each $s$.
    
    Fix $s$. Removing edges cannot create a connection to infinity, so $z_s(p)\geq z_s(1)$ for every $p\leq1$.
    If $z_s(1)=1$, this implies $z_s(p)=1$, so we are done.
    
    Suppose now that $z_s(1)<1$, and let
    \[
        f_p(z)=1-p\lambda_s+p\lambda_s z^{d-1}-z.
    \]
    Since $\lambda_s>0$ and $d\geq3$, the function $f_1$ is strictly convex. As $f_1(z_s(1))=f_1(1)=0$, this implies
    \[
        f_1(r)<0
        \qquad\text{whenever }z_s(1)<r<1.
    \]
    Fix such an $r$. For $p$ sufficiently close to $1$, we still have $f_p(r)<0$, whereas $f_p(0)=1-p\lambda_s>0$. Therefore, $f_p$ has a zero below $r$. Since $z_s(p)$ is its smallest zero in $[0,1]$, we obtain
    \[
        z_s(1)\leq z_s(p)<r.
    \]
    Letting $r\downarrow z_s(1)$ proves $z_s(p)\to z_s(1)$.
    Substituting this into the expression for $\Theta_p(w)$ completes the first part.

    For positivity, by monotonicity it suffices to take $w=w_c(d,q)$.
    Let $R$ be the largest fixed point of \eqref{eq:boundary-law},
    and put $x=R^{1/(d-1)}$. Since $(q-1)^{2(d-1)/d}$ is a fixed
    point at this value of $w$, we have $x\geq(q-1)^{2/d}>1$.
    The percolation rule and \eqref{eq:boundary-law} give
    \[
        \lambda_+=\frac{wR}{(1+w)R+q-1}
        =\frac{x^{d-2}}{\sum_{j=0}^{d-2}x^j}>\frac1{d-1}.
    \]
    Thus, taking $s=+$, we have $f_1'(1)>0$, so $f_1(z)<0$ just to the left of $1$. 
    Since $f_1(0)>0$, there is a zero in $(0,1)$. 
    Consequently $z_+(1)<1$, and $\pi_+>0$ gives $\theta(w)=\Theta_1(w)>0$.
\end{proof}

\begin{proof}[Proof of Proposition~\ref{thm:unique-giant}]
    Write $\nu^\f=\nu^\f_{q,w}$ and $\nu^\w=\nu^\w_{q,w}$.
    We first prove estimates on the free and wired events of
    Remark~\ref{rem:critical_rc_wired}, including at criticality.
    Theorem~\ref{thm:main} then determines which events exhaust the probability.
    
    \textit{Case 1. Disordered phase.}
    Assume $w\leq w_c(d,q)$.

    For $A_n\subseteq E(G_n)$, let
    \[
    U_k=\{v\in V(G_n):|C_{A_n}(v)|\le k\}.
    \]
    Since $w\le w_c(d,q)<q/(d-2)$, the free measure  $\nu^\f$ does not percolate. Thus, for every  $\varepsilon>0$, we may choose $k$ sufficiently large that
    \[
        \nu^\f(|C(o)|>k)<\varepsilon/3.
    \]
    The event $|C(o)|>k$ is determined by the open edges in the radius-$k$ ball: a connected component with more than $k$ vertices already contains $k+1$ connected vertices within that ball.
    On the event $F_{k,\varepsilon/3}$, we therefore have
    \[
        1-\frac{|U_k|}{N_n}<\frac{2\varepsilon}{3}.
    \]
    Since $\tfrac{a_n}{N_n}\le\max\{\tfrac{k}{N_n},1-\tfrac{|U_k|}{N_n}\}$, this implies  $\tfrac{a_n}{N_n}<\varepsilon$ for all sufficiently large $n$.
    In particular,
    \begin{equation}\label{eq:free-phase-giant}
        \Pp(F_{k,\varepsilon/3},\,a_n\ge\varepsilon N_n)=0.
    \end{equation}
    By Theorem~\ref{thm:main},  applied with tolerance $\varepsilon/6$,  $\Pp(F_{k,\varepsilon/3}^c)\appn0$  when $w<w_c(d,q)$, proving the subcritical case.
    
    Notice that \eqref{eq:free-phase-giant} also holds at $w=w_c(d,q)$, which we will use in Case 3.

    \vspace{10pt}
    \textit{Case 2. Ordered phase}

    Assume $w\geq w_c(d,q)$. By Lemma~\ref{lem:glue_large_comp},
    $\theta=\theta(w)>0$. Fix $\varepsilon>0$ and choose  $0<\eta<\min\{\varepsilon/10,\theta/10\}$.
    We will prove the following slightly stronger statement: for some fixed $R$,
    \begin{equation}\label{eq:wired-phase-giant}
        \Pp\left(
            W_{R,\eta}\cap
            \left\{\left|\frac{a_n}{N_n}-\theta\right|>\varepsilon
                \ \text{or}\ b_n\ge\varepsilon N_n\right\}
            \right)\appn0.
    \end{equation}
    First, choose $k$ sufficiently large that
    \[
        \nu^\w(|C(o)|>k)<\theta+\eta.
    \]  
    Thus, whenever $R\ge k$, on the event $W_{R,\eta}$,
    \begin{equation}\label{eq:large-component-upper-mass}
        1-\frac{|U_k|}{N_n}<\theta+2\eta.
    \end{equation}
    This already bounds the total proportion of vertices belonging to large components.

    We now establish the lower bound on $a_n$ by sprinkling. By Lemma~\ref{lem:glue_large_comp}, choose $p<1$ sufficiently close to $1$ that $\Theta_p(w)>\theta-\eta$. Independently keep each open edge of $A_n$ with probability $p$, obtaining $(A_n)_p$.
    Let
    \[
        \rho=\frac{(1-p)w}{q+(1-p)w}.
    \]
    Choose $K>k$ sufficiently large for Lemma~\ref{lem:expander-sprinkling}, with parameter $\min\{\rho,\eta\}$, and take $R\ge K$.

    Let $V_n(K)$ be the set of vertices belonging to components of size at least $K$ in $(A_n)_p$. 
    By the independent decoration argument in the proof of 
    Proposition~\ref{prop:decoration}, the local statistics of $(A_n)_p$ are exponentially close to $\nu^\w_p$ whenever those of $A_n$ are sufficiently close to $\nu^\w$.

    In particular, taking $R\geq K$, we obtain
    \[
        \Pp\left(
            W_{R,\eta},\
            \frac{|V_n(K)|}{N_n}
            <\nu^\w_p(|C(o)|\ge K)-2\eta
        \right)\appn0.
    \]
    Since
    \[
        \nu^\w_p(|C(o)|\ge K)
        \ge
        \Theta_p(w)>\theta-\eta,
    \]
    this shows that
    \begin{equation}\label{eq:large_comps_in_perc}
        \Pp\left(
            W_{R,\eta},\
            \frac{|V_n(K)|}{N_n}<\theta-3\eta
        \right)\appn0.
    \end{equation}

    By Remark~\ref{rem:sprinkling-coupling}, applied with deletion probability $1-p$, we can preserve the joint law of $(A_n,(A_n)_p)$ and add a Bernoulli configuration $B_n$ of intensity $\rho$, independent of $(A_n)_p$, such that
    \[
        (A_n)_p\cup B_n\subseteq A_n.
    \]
    
    Condition on $(A_n)_p$. Apply Lemma~\ref{lem:expander-sprinkling} with parameter $\min\{\rho,\eta\}$ to its components of size at least $K$. Its uniform bound and monotonicity give
    \[
        \Pp\left(
            |V_n(K)|>3\eta N_n,\,
            a_n<|V_n(K)|-\eta N_n
        \right)\appn0.
    \]
    Indeed, on this event the components of $A_n$ can be grouped into two unions, each containing at least $\eta N_n$ vertices of $V_n(K)$. 
    The corresponding families of retained components have no path between them in $B_n$, which is precisely the failure event controlled by the lemma.

    Since $\theta-3\eta>3\eta$, combining this estimate with \eqref{eq:large_comps_in_perc} yields
    \[
        \Pp\left(
            W_{R,\eta},\,
            \frac{a_n}{N_n}<\theta-4\eta
        \right)\appn0.
    \]
            
    The lower bound gives $a_n>k$ for all sufficiently large $n$, outside an event of probability $\appn0$, on $W_{R,\eta}$.
    If $b_n>k$, then both largest components are counted in $N_n-|U_k|$, so $a_n+b_n\le N_n-|U_k|$.
    Together with \eqref{eq:large-component-upper-mass} and the lower bound just proved, this gives, with probability $\appn1$ on $W_{R,\eta}$,
    \[
        \theta-4\eta<\frac{a_n}{N_n}\le \theta+2\eta,
        \qquad
        b_n\le\max\{k,6\eta N_n\}.
    \]
    Our choice of $\eta$ proves \eqref{eq:wired-phase-giant}.

    When $w>w_c(d,q)$, Theorem~\ref{thm:main}, applied with tolerance $\eta/2$, gives $\Pp(W_{R,\eta}^c)\appn0$, completing the supercritical case. As in Case 1, the phase-dependent estimate \eqref{eq:wired-phase-giant} also holds at $w=w_c(d,q)$.

    \textit{Case 3. Critical.}

    Let $w=w_c(d,q)$ and write $\theta=\theta(w)>0$. Let $0<\varepsilon<\theta$ and choose
    \[
        0<\eta<\min\{\varepsilon,\theta-\varepsilon\}.
    \]
    Let $W_n=W_{1,a/2}$, where $a>0$ is defined in Remark~\ref{rem:critical_rc_wired}, so that $\Pp(W_n)=p_n$.
    
    By the phase-dependent conclusions of Cases 1 and 2, we may choose $R\geq1$ sufficiently large and $0<\delta<a/4$ sufficiently small that
    \[
        \Pp\left(F_{R,\delta},\,a_n\geq\eta N_n\right)\appn0
    \]
    and
    \[
        \Pp\left(
            W_{R,\delta}\cap
            \left\{
            \left|\frac{a_n}{N_n}-\theta\right|>\eta
            \ \text{or}\ b_n\geq\eta N_n
            \right\}
        \right)\appn0.
    \]
    Thus, outside an exponentially unlikely event, the free phase has no component of size $\eta N_n$, whereas the wired phase has a unique giant whose density differs from $\theta$ by at most $\eta$.
    
    The expander part of Theorem~\ref{thm:main} applied with tolerance $\delta/2$ gives
    \[
        \Pp\left((F_{R,\delta}\cup W_{R,\delta})^c\right)\appn0.
    \]
    Moreover, since the free and wired measures are already separated at radius one and $\delta<a/4$,
    \[
        W_{R,\delta}\subseteq W_n,
        \qquad
        F_{R,\delta}\subseteq W_n^c.
    \]
    Consequently, outside an exponentially unlikely event,
    \[
        \begin{cases}
            a_n/N_n<\eta, & \text{on }W_n^c,\\
            |a_n/N_n-\theta|\leq\eta, & \text{on }W_n,
        \end{cases}
        \qquad
        b_n<\eta N_n.
    \]
    
    Our choice of $\eta$ therefore shows that $a_n/N_n>\varepsilon$ exactly on $W_n$, while $|a_n/N_n-\theta|>\varepsilon$ exactly on $W_n^c$,
    outside an exponentially unlikely event.
    Since $\Pp(W_n)=p_n$, we obtain
    \[
        \Pp(b_n\geq\varepsilon N_n)\appn0,
        \qquad
        \Pp\left(\frac{a_n}{N_n}>\varepsilon\right)\appn p_n,
    \]
    and
    \[
        \Pp\left(
        \left|\frac{a_n}{N_n}-\theta\right|>\varepsilon
        \right)\appn 1-p_n.
    \]
    This completes the proof.

\end{proof}
The previous proof actually relies only on the fact the a sample locally looks like the wired measure. This gives us the following generalization. As its proof is literally the same, we omit its proof.

\begin{Prop}
    Let $d\geq3$, $q>1$ and $w>0$. Let $(G_n)$ be a sequence of $d$-regular graphs converging locally to $T_d$, and suppose that every  $G_n$ is an $\alpha$-edge expander for some fixed $\alpha>0$.
    Let $A_n\sim\phi_{G_n,q,w}$ and retain the notation $N_n,a_n,b_n,\theta(w)$ of Proposition~\ref{thm:unique-giant}. Suppose that for every fixed $r\in\N$ and $\delta>0$,
    \[
     \Pp\!\left(d_{\TV}(S_r(A_n),\nu^{\w}_{q,w}|_{B(o,r)})>\delta\right)\appn0.
    \]
    Then for every $\varepsilon>0$,
    \[
     \Pp\!\left(\left|\frac{a_n}{N_n}-\theta(w)\right|>\varepsilon
           \ \text{or}\ b_n\geq\varepsilon N_n\right)\appn0.
    \]
\end{Prop}

\section{Conclusion and remarks}

We have determined the typical local landscape of the random-cluster model for $q>2$ on essentially large-girth sequences of $d$-regular graphs. For $d$-regular graph sequences, the essentially large-girth assumption is equivalent to Benjamini--Schramm convergence to the infinite $d$-regular tree.

A natural question is how the local landscape behaves for $1<q<2$. In this range, the comparison with the percolated two-spin model used here does not give the correct free energy; see \cite{bencs2023random}. 
In a companion paper \cite{BBC2}, we use similar techniques to show that the local landscape is close to a percolated plus-boundary Gibbs measure.

\bibliographystyle{plain}

\bibliography{local_limit_q_gt_2}

\end{document}